\documentclass[11pt,a4paper]{article}
\usepackage[T1]{fontenc}
\usepackage[utf8]{inputenc}
\usepackage{lmodern}
\usepackage[margin=25mm]{geometry}
\usepackage{amsmath,amssymb,amsthm,mathtools}
\usepackage{enumitem}
\usepackage[dvipsnames]{xcolor}
\usepackage[colorlinks=true,linkcolor=MidnightBlue,citecolor=MidnightBlue,urlcolor=MidnightBlue]{hyperref}
\usepackage[capitalise,nameinlink,noabbrev]{cleveref}

\usepackage[dvipsnames]{xcolor}
\colorlet{red}{black}
\colorlet{blue}{black}
\colorlet{ForestGreen}{black}

\usepackage{aliascnt}
\numberwithin{equation}{section}
\newtheorem{theorem}{Theorem}[section]
\newcommand{\newsharedtheorem}[2]{%
  \newaliascnt{#1}{theorem}%
  \newtheorem{#1}[#1]{#2}%
  \aliascntresetthe{#1}%
  \crefname{#1}{#2}{#2s}}
\newsharedtheorem{proposition}{Proposition}
\newsharedtheorem{lemma}{Lemma}
\newsharedtheorem{corollary}{Corollary}
\theoremstyle{definition}
\newsharedtheorem{definition}{Definition}
\newsharedtheorem{assumption}{Assumption}
\theoremstyle{remark}
\newsharedtheorem{remark}{Remark}
\newsharedtheorem{example}{Example}
\setlist{itemsep=2pt,topsep=4pt}
\allowdisplaybreaks[1]

\newcommand{\E}{\mathbb E}
\newcommand{\PP}{\mathbb P}
\newcommand{\C}{\mathbb C}
\newcommand{\R}{\mathbb R}
\newcommand{\N}{\mathbb N}
\newcommand{\ii}{\mathrm i}
\newcommand{\HS}{\mathrm{HS}}
\DeclareMathOperator{\Tr}{Tr}
\DeclareMathOperator{\spn}{span}
\DeclareMathOperator{\ran}{ran}
\renewcommand{\Im}{\operatorname{Im}}
\renewcommand{\Re}{\operatorname{Re}}
\newcommand{\pt}[1]{\langle #1\rangle}
\newcommand{\cB}{\mathcal B}
\newcommand{\cS}{\mathcal S}
\newcommand{\cK}{\mathcal K}
\newcommand{\cT}{\mathcal T}
\newcommand{\cP}{\mathcal P}

\newcommand{\fD}{\mathfrak D}
\newcommand{\eps}{\varepsilon}
\newcommand{\WR}[1]{\underline{W#1}}
\newcommand{\ntr}{\frac1N\Tr_{dN}}

\newcommand{\Zq}{\ntr\bigl(M_1\,\underline{WR_1AR_2}\,C\bigr)}

\title{\bfseries Bulk universality for polynomials of Wigner matrices}
\author{Alice Guionnet\thanks{Unit\'e de Math\'ematiques Pures et Appliqu\'ees, \'Ecole normale sup\'erieure de Lyon
. Email: \href{mailto:alice.guionnet@ens-lyon.fr}{alice.guionnet@ens-lyon.fr}}
\and Jiaoyang Huang\thanks{Courant Institute of Mathematical Sciences, New
York University. Email: \href{mailto:jh4427@nyu.edu}{jh4427@nyu.edu}}
\and Xiaoyu Wang\thanks{Courant Institute of Mathematical Sciences, New
York University. Email:
\href{mailto:xiaoyu.w@nyu.edu}{xiaoyu.w@nyu.edu}}}
\date{}

\begin{document}
\maketitle

\begin{abstract}
Let $H_N=p(X_1,\dots,X_k)$, where $X_1,\dots,X_k$ are independent $N\times N$ Wigner
matrices and $p$ is a fixed self-adjoint noncommutative polynomial. We call $p$
\emph{noncomposite} if it cannot be written as $F(q)$ with $F$ a one-variable polynomial
of degree at least two and $q$ a noncommutative polynomial. We show that if $p$ is
noncomposite, then at all but finitely many energies in the bulk, the local eigenvalue
statistics of $H_N$ coincide with those of the GOE in the real symmetric case and of the
GUE in the complex Hermitian case. We analyze the resolvent $(H_N-z)^{-1}$ through a
self-adjoint linearization in which the spectral parameter $z$ multiplies the rank-one
projection $J=e_1e_1^*$ rather than the identity. The proof combines stability estimates
for the associated matrix Dyson equation, a two-resolvent local law, and weak quantum
unique ergodicity in a mesoscopic spectral window. Together, these yield microscopic loop
equations, from which the characterization theorem of Bourgade and Huang identifies the
limiting point process.
\end{abstract}
\setcounter{tocdepth}{1}
\tableofcontents

\section{Introduction}\label{sec:intro}

The Wigner--Dyson--Mehta universality conjecture asserts that, after rescaling by the
local mean eigenvalue spacing, the local eigenvalue statistics of large random matrices
converge to limits that depend only on the symmetry class of the model. For Wigner
matrices, whose entries are independent up to the symmetry constraint, the conjecture
has by now been resolved. After Johansson's work on Gaussian divisible ensembles
\cite{J01}, bulk universality was established in \cite{EPRSY10,ESY11,TV11}. These works
initiated what has become the most robust approach, the three-step strategy: (i) prove an
optimal local law; (ii) prove universality for matrices with a small Gaussian component,
using the local relaxation of Dyson Brownian motion; and (iii) remove this Gaussian
component by a comparison argument. The same strategy yields universality at fixed
energy \cite{BEYY16,LSY19}; see \cite{EYbook} for a comprehensive account. Combined
with a stability analysis of the vector and matrix Dyson equations, which supplies the
local law in step (i), it has been extended to matrices with general variance profiles
\cite{AEK17} and with correlated entries \cite{AEK19,EKS19,Che2017}. The strategy has
also been carried out beyond mean-field models, for random band matrices, whose variance
profile vanishes outside a band of width $W$ around the diagonal
\cite{BYY20,YY25,ER25,dubova2025delocalization2,dubova2025delocalization3}; see also
\cite{SS21} for a supersymmetric approach. Likewise, it gives universality for sparse
random matrices, such as the adjacency matrices of Erd\H{o}s--R\'enyi graphs and of
random $d$-regular graphs, when the
average degree grows with the size of the graph
\cite{erdHos2013spectral,erdHos2012spectral,BHKY17,huang2015bulk}.

In this article, we study polynomials in several independent random matrices, a natural
class of models with strongly correlated entries. Voiculescu's theorem that independent
GUE matrices are asymptotically free \cite{Voi91}, later extended to Wigner matrices (see
e.g.\ \cite{AGZ}), implies that the empirical eigenvalue distribution of a self-adjoint
polynomial $p(X_1,\dots,X_k)$ is described by free probability: it converges to the law
$\mu_p$ of $p(s_1,\dots,s_k)$, where $(s_1,\dots,s_k)$ is a free semicircular family.
The measure $\mu_p$ has compact connected support, because the $C^*$-algebra generated by
a free semicircular family is projectionless \cite{VoiculescuPim}. Moreover, if $p$ is
not constant, $\mu_p$ has no atoms \cite{SS15,MSW17,CS16}. The fluctuations of traces of
such polynomials are asymptotically Gaussian \cite{AGZ,Cabanal01,G02,GMS}. Their large
deviations have been studied as a step towards a noncommutative entropy theory
\cite{Voi94,BCG03,G02}, but remain mysterious \cite{jekel26}. The convergence of the
extreme eigenvalues of polynomials in random matrices was established in
\cite{HT,Male12,And13}, and, more recently, a large deviation principle for the largest
eigenvalue was derived in the Gaussian case \cite{GHR}. A central tool in the study of
such polynomials is the linearization trick \cite{HT,And13,BMS17,HMS18}, which replaces
$p(X_1,\dots,X_k)$ by a block matrix that is affine in the $X_r$, with deterministic
matrix coefficients.

On mesoscopic scales,
Anderson proved a local law for the anticommutator $X_1X_2+X_2X_1$ \cite{And15}, and
Erd\H{o}s, Kr\"uger and Nemish established the optimal local law for general self-adjoint
polynomials under stability conditions on the associated Dyson equation \cite{EKN}; see
also \cite{EKNdots} for rational functions and \cite{FKN24} for the edges of quadratic
polynomials. 
Yet, universality of the local fluctuations \textcolor{red}{ has } so far only been derived for polynomials which are perturbations of Gaussian ensembles  \cite{FG}. These  fluctuations were analyzed 
by the  comparison with  Gaussian matrices by  the construction of approximate transport maps, which is an approach initiated in \cite{BFG15} in the context of $\beta$-ensembles. 
Such \textcolor{red}{an approach heavily relies } on the fact that the polynomial is  a small perturbation of a linear function in order to construct these transport maps as converging series.  Specific polynomials with an exact determinantal
structure could also be studied,  see e.g.\ \cite{AI15} and \cite{AKW13,KZ14,LWZ16} for the local statistics of
the squared singular values of products $X_M\cdots X_2 X_1$ of Ginibre matrices. For products of non-Gaussian matrices with
independent entries, the global law is known \cite{OS11}, and local universality of the
complex eigenvalues was proved under a four-moment matching hypothesis \cite{KOV20}

It's also difficult to generalize the three steps strategy.
As the entries of $p(X)$ have a nonlocal correlation structure, the
comparison and dynamical tools developed for Wigner-type matrices do not directly apply here .
As pointed out in \cite{EKN}, the Dyson Brownian motion cannot be run on the linearized matrix either. This
would require a small Gaussian component in every block, but a linearization has many
zero blocks by construction.  
 There is also a genuine algebraic obstruction. If $p$ is composite, that is $p$ can be written as
$p=F(q)$ with some polynomials $F,q$ and $\deg F\ge2$, the eigenvalues of $p(X)$ near $E$ come from several regions
of the spectrum of $q(X)$, one for each preimage of $E$ under $F$, and a single
$\mathrm{Sine}_\beta$ process cannot be expected in general (see
\cref{rem:why-noncomposite}). We shall prove in this article that this is the \textcolor{red}{ main  }obstruction towards universality.

In this paper we prove fixed-energy bulk universality for every \emph{noncomposite}
self-adjoint polynomial of Wigner matrices, outside a finite set of energies that depends
only on $p$ (\cref{thm:main}).
The proof uses neither the Dyson Brownian motion nor transport maps.
Instead, it relies on the recent characterization of the $\mathrm{Sine}_\beta$ point process by
Bourgade and Huang \cite{BH}: for every rational $\beta>0$, \textcolor{red}{ the } $\mathrm{Sine}_\beta$ point process is the
unique solution of the hierarchy of bulk loop equations, so that universality follows once
these equations are verified approximately for the microscopic Stieltjes transform of the
model. In \cite{BH}, this criterion yields a short proof of fixed-energy universality for
Wigner matrices and bulk universality for random regular graphs of polylogarithmic degree.
The authors also observe that, for matrices with a variance profile, a form of quantum
unique ergodicity (QUE) is the additional input needed to derive the loop equations. This
is precisely the situation for polynomials: the identity produced by the linearization is
matrix valued, and reducing it to the universal scalar hierarchy requires a QUE statement
for the lifted eigenvectors. We prove such a statement, in a summed and averaged weak form
sufficient for this purpose, from two-resolvent estimates for the linearized resolvent. 

Microscopic loop equations were also the key tool in the recent proof of edge
universality for random regular graphs of fixed degree \cite{HMY24}. In the bulk,
universality for random $d$-regular graphs with any fixed $d\ge3$ was proved in
\cite{HHW26} by combining quantitative eigenvector moment estimates, which identify
Gaussian-wave limits of the eigenvectors, with microscopic bulk loop equations and the
characterization theorem of \cite{BH}. Their argument has the same two-step structure as
ours: an eigenvector input, followed by the derivation of approximate loop equations.
However, it requires a local law down to the optimal scale, whereas our framework for
proving bulk universality for random matrices with general entry distributions does not.

The deterministic input is an analysis of the matrix Dyson equation of the
linearization. The stability theory of this equation typically relies on a flatness
assumption on the self-energy operator \cite{AEK19}, which fails for linearizations of
polynomials, since most coefficient matrices are degenerate. We replace flatness by the
irreducibility of the normalized coefficient tuple of a minimal linearization.
Irreducibility is derived from noncompositeness by combining the free Bertini theorem of
Vol\v{c}i\v{c} \cite{V}, whose proof rests on Bergman's centralizer theorem \cite{Ber69}
and which is the free analogue of a classical theorem of Stein \cite{Ste89}, with the
factorization theory of noncommutative polynomials through minimal realizations of
Helton, Klep and Vol\v{c}i\v{c} \cite{HKV}; see \cite{Cohn06,BR11} for background on free
algebras and realizations. A Perron--Frobenius argument for irreducible positive maps
\cite{EH} then shows that the two-point stability operator has the one-dimensional kernel
required in the probabilistic part of the proof.

The weak QUE estimate follows from a two-resolvent local law, as in \cite{CES21} (see also
\cite{ER24} for Wigner-type matrices). More precisely, we first prove a two-resolvent local
law that holds with overwhelming probability, using the cumulant expansion as developed in
\cite{LS18,HKR18,HK20}, and then a bound in expectation, for regular test matrices, with a
smaller error term. Since only a weak form of QUE is needed, these two-resolvent estimates
need not hold down to the optimal scale; a similar idea appears in \cite{YY25}. In an accompanying article \cite{GHW}, the same proof strategy was used to study the bulk eigenvalue statistics of block Wigner matrices.

Our result might be \textcolor{red}{  complemented } by a more refined study of 
the finite exceptional set in \cref{thm:main}. Moreover, 
the composite case  could be studied: it should lead to superpositions of several independent bulk processes,
which would require multi-mode loop equations. Since \cite{BH} also characterizes the
$\mathrm{Airy}_\beta$ process through edge loop equations, and square-root edges are known
for quadratic polynomials \cite{FKN24}, we expect a similar strategy may apply at regular edges.

\subsection{The model}

Let $\C\langle x_1,\dots,x_k\rangle$ be the algebra of noncommutative polynomials in $k$
variables. Its involution $*$ conjugates the coefficients and reverses the order of every
word (the variables are self-adjoint).

\begin{definition}[Polynomials of Wigner matrices]\label{def:model}
Fix $k\in\N$ and $\beta\in\{1,2\}$. For each $N\in\N$ we consider the $N\times N$
random matrix
\begin{equation}\label{eq:HN}
  H_N:=p(X_1,\dots,X_k),
\end{equation}
where $p\in\C\langle x_1,\dots,x_k\rangle$ is a fixed ($N$-independent) nonconstant
polynomial with $p=p^*$, with real coefficients if $\beta=1$, and $X_1,\dots,X_k$ are
independent $N\times N$ random matrices. Each $X_r=\bigl((X_r)_{ij}\bigr)_{i,j=1}^N$ has
independent entries up to the symmetry constraint $X_r=X_r^*$, that satisfy
\begin{equation}\label{eq:wigner-mean}
  \E\bigl[(X_r)_{ij}\bigr]=0,\qquad r\in\{1,\dots,k\},\quad i,j\in\{1,\dots,N\}.
\end{equation}
We consider both real symmetric ($\beta=1$) and complex Hermitian ($\beta=2$) $X_r$;
accordingly, $H_N$ is real symmetric if $\beta=1$ and complex Hermitian if $\beta=2$.

\textbf{\textit{Assumption (A).}} The variances of the entries satisfy, for all
$r\in\{1,\dots,k\}$ and $i,j\in\{1,\dots,N\}$,
\begin{equation}\label{ass:A}\tag{A}
  \E\bigl|(X_r)_{ij}\bigr|^2=\frac1N\quad(i\neq j),\qquad
  \E\bigl[(X_r)_{ii}^2\bigr]=\frac{v_{r,i}}N,\qquad 0\le v_{r,i}\le C_{\rm diag},
\end{equation}
for some $N$-independent constant $C_{\rm diag}$; if $\beta=2$ we assume in addition that
$\E\bigl[(X_r)_{ij}^2\bigr]=0$ for $i\neq j$.

\textbf{\textit{Assumption (B).}} All higher moments of $\sqrt N(X_r)_{ij}$ are uniformly
bounded in $N$, that is, for all $q\in\N$ there exists a positive constant $C_q$ such that
for all $r\in\{1,\dots,k\}$ and $i,j\in\{1,\dots,N\}$,
\begin{equation}\label{ass:B}\tag{B}
  \E\bigl[|(X_r)_{ij}|^q\bigr]\le\frac{C_q}{N^{q/2}}.
\end{equation}
\end{definition}

We write $\lambda_1\le\dots\le\lambda_N$ for the eigenvalues of $H_N$, with an
orthonormal eigenbasis $u_1,\dots,u_N$ (chosen real if $\beta=1$).

Let $s_1,\dots,s_k$ be free semicircular elements of variance one in a tracial
$W^*$-probability space $(\mathcal A,\tau)$, and let $\mu_p$ be the distribution of
$p(s_1,\dots,s_k)$. It is the limit of the empirical spectral measure of $H_N$. We use
the Stieltjes transform convention $\int\frac{\mu(dx)}{x-z}$, and write
\[
  \rho(E):=\frac1\pi\lim_{\eta\downarrow0}\Im\int\frac{\mu_p(dx)}{x-E-\ii\eta}
\]
whenever the limit exists. An energy $E$ is a \emph{bulk energy} if $0<\rho(E)<\infty$.

\begin{definition}[Noncomposite polynomials]\label{def:noncomposite}
$p$ is \emph{composite} if $p=F(q)$ for some $q\in\C\langle x_1,\dots,x_k\rangle$ and
some one-variable polynomial $F\in\C[t]$ with $\deg F\ge2$. Otherwise $p$ is
\emph{noncomposite}.
\end{definition}

The inner polynomial $q$ need not be linear or self-adjoint. For example,
$x_1x_2+x_2x_1$ and $x_1^2+x_2$ are noncomposite, while $(x_1x_2+x_2x_1)^2$ is composite.
(\textcolor{blue}{ A composition }of total degree two must be $F(q)$ with $F$ quadratic and
$q$ affine; then the quadratic part of $F(q)$ is a multiple of $\ell^2$ with $\ell$ linear,
which cannot be $x_1^2$ while the linear part contains $x_2$.)

\begin{remark}[Why noncompositeness]\label{rem:why-noncomposite}
If $p=F(q)$ with $q$ self-adjoint, then the eigenvalues of $H_N$ near $E$ are
$F(\mu)$ for eigenvalues $\mu$ of $q(X)$ near the (possibly several) points of
$F^{-1}(E)$. Distinct regular preimages of $E$ can therefore contribute different
families of eigenvalues to the same microscopic window. The polynomial mapping alone
does not establish independence of these contributions or identify their joint
limiting statistics. Noncompositeness is used in \cref{sec:S} to obtain irreducibility
of the normalized pencil outside a finite set of energies; this irreducibility gives
the one-dimensional stability kernel required in the proof.
\end{remark}

\subsection{Main result}

Let $\mathrm{Sine}_\beta$ denote the bulk point process of GOE ($\beta=1$) or GUE
($\beta=2$), normalized to have intensity $1/\pi$, i.e.\ $\E\,\mathrm{Sine}_\beta(I)=|I|/\pi$.

\begin{theorem}[Bulk universality]\label{thm:main}
Let $H_N$ be the polynomial of Wigner matrices as defined in \cref{def:model}, and suppose $p$ is noncomposite. There is a finite set
$\mathcal E_p\subset\R$, depending only on $p$, such that for every
bulk energy $E\notin\mathcal E_p$,
\begin{equation}\label{eq:main-pp}
  \sum_{\ell=1}^N\delta_{N\pi\rho(E)(\lambda_\ell-E)}\ \Longrightarrow\ \mathrm{Sine}_\beta
\end{equation}
in distribution, for the vague topology.
\end{theorem}

The proof splits into a deterministic part and a probabilistic part. The probabilistic
part does not use noncompositeness; it only uses two deterministic conditions (R) and (S)
at the energy $E$, defined in \cref{def:RS} below. Accordingly, \cref{thm:main} is the
combination of two statements: (R) and (S) hold at every bulk energy outside a finite set
if $p$ is noncomposite (\cref{prop:generic}), and \eqref{eq:main-pp}
holds at every bulk energy where (R) and (S) hold, without any further assumption on $p$
(\cref{prop:regular}).

\subsection{Strategy of the proof}

\paragraph{Linearization.} To analyze the polynomial dependence of $H_N$ on the $X_r$,
we introduce fixed self-adjoint
$d\times d$ matrices $K_0,\dots,K_k$ such that, with $J:=e_1e_1^*\in M_d(\C)$, the
$(1,1)$ block of the inverse of the $dN\times dN$ matrix
\[
  L_N(z):=(K_0-zJ)\otimes I_N-\sum_{r=1}^kK_r\otimes X_r
\]
is $(H_N-z)^{-1}$. We call $R(z):=L_N(z)^{-1}$ the \emph{linearized resolvent}.
The spectral parameter \textcolor{blue}{z}  multiplies $J$, which consequently appears in the resolvent
and Ward identities. The Schur decomposition in \cref{lem:schur} relates $R$ to the
spectral decomposition of $H_N$ and provides the estimates used below.

\paragraph{Step 1: deterministic analysis (\cref{sec:deterministic}).} The deterministic
approximation of the partial trace  \textcolor{blue}{$\pt{R(z)}= (\mathrm{id}_d\otimes \frac{1}{N} \Tr_N ) R(z)$} is the solution $M(z)$ of a matrix Dyson
equation (MDE) \textcolor{blue}{introduced in Section \ref{sec:deterministic}. With the notations of this section, we need two conditions at the energy $E$ in order to estimate this solution. They roughly state as (we refer to the precise definition in \Cref{s:defRS})}
\begin{itemize}
  \item[(R)] the one-point stability operator $X\mapsto X-M(z)\cS[X]M(z)$ is uniformly
  invertible near $E$;
  \item[(S)] the two-point stability  \textcolor{red}{ operators $X\mapsto X-M(E+\ii0)\cS[X]M(E-\ii0)$ and $X\mapsto X-M(E-\ii0)\cS[X]M(E+\ii0)$ have} a
  one-dimensional kernel, spanned by $\Im M(E+\ii0)$.
\end{itemize}
We prove that
(R) fails only at finitely many energies (algebraicity of $M$), and that (S) fails only at
finitely many energies if $p$ is noncomposite (the free Bertini theorem and
Helton--Klep--Vol\v{c}i\v{c} factorization theory reduce (S) to irreducibility of the
matrices $M(E+\ii0)K_r$, followed by Perron--Frobenius theory for positive maps). This is
 \cref{prop:generic}.

\paragraph{Step 2: local laws (\cref{sec:locallaws}).} The one-resolvent local law for
$R(z)$ is known \cite{EKN}. Using cumulant expansions, we define the determinstic approximation $M^{(A)}_{1,2}$ of the two-resolvent   in Lemma \ref{lem:two-point} for every $A\in M_{d}(\mathbb C)$,   \textcolor{red}{ so that,} 
\begin{itemize}
  \item the two-resolvent law
 \textcolor{ForestGreen}{ $\|\pt{R(z_1)A\otimes I_N R(z_2)}-M^{(A)}_{1,2}\|\prec\frac1{N\eta^2}$} for all bounded $A$;
  \item a better bound \emph{in expectation} when $A$ and the test matrix are
  \emph{regular} (orthogonal to $\Im M(E+\ii0)$ in a suitable sense).
\end{itemize}

\paragraph{Step 3: weak QUE (\cref{sec:que}).} Taking $\eta_*=N^{-3/5}$ in the expectation
bound of two-resolvent law with regular observables, and using positivity of $\Tr( \Im RA\otimes I_N\Im R A^*\otimes I_N)$, we show that the eigenvectors with eigenvalues in
$[E-\eta_*,E+\eta_*]$ satisfy QUE in an averaged $L^2$ sense, with error $N^{-1/5+\xi}$
in expectation.

\paragraph{Step 4: loop equations and identification (\cref{sec:loop}).} At the microscopic
scale $\eta\sim N^{-1}$, a cumulant expansion of the identity
$\frac1N\Tr_{dN}(L_N(z)R(z))=d$ yields a finite-$N$ Schwinger--Dyson equation. Weak QUE
identifies all the terms with expressions in the scalar Stieltjes transform $s_N$, which
yields the bulk loop equations with error $O(N^{-1/10+\eps})$. The characterization
theorem of Bourgade--Huang \cite{BH} then identifies the limit as $\mathrm{Sine}_\beta$
(\cref{prop:regular}).

Three features of the linearization enter these estimates:
\begin{enumerate}
  \item the Ward identity is $RJR^*=\Im R/\eta$; for the
  Hilbert--Schmidt bounds we use the inequality $RR^*\le C+C\eta^{-1}\Im R$
  (\cref{lem:schur}(vi));
  \item the resolvent contains a $z$-independent background $R_\infty$, and the
  lifted eigenvectors $v_\ell$ satisfy
  $\langle v_\ell,Jv_{\ell'}\rangle=\delta_{\ell\ell'}$ (\cref{lem:schur}(v));
  \item the scalar trace identity for two-resolvent chains in different half planes
  uses $J$ (\cref{lem:two-point}(v)).
\end{enumerate}

\subsection{Notation}

We use the following conventions throughout the article.
\begin{itemize}
  \item  \textcolor{blue}{For $\ell\in\mathbb N$, $\Tr_\ell$ }\textcolor{red}{ denotes }the unnormalized traces on $M_\ell(\C)$. $\|\cdot\|$ is the operator norm and $\|X\|_\HS=(\Tr X^*X)^{1/2}$ the
  (unnormalized) Hilbert--Schmidt norm.
  \item We work on $\C^d\otimes\C^N$. Indices $a,b\in\{1,\dots,d\}$ are \emph{internal},
  indices $i,j\in\{1,\dots,N\}$ are \emph{site} indices. A $dN\times dN$ matrix is
  written $X=\sum_{i,j}X^{ij}\otimes E_{ij}$ with blocks $X^{ij}\in M_d(\C)$.
  A matrix $B\in M_d(\C)$ is identified with $B\otimes I_N$ when it multiplies
  a $dN\times dN$ matrix.
  \item $\pt{X}$ always denotes the \emph{partial} trace over the site index,
  \[
    \pt{X}:=(\mathrm{id}_d\otimes\operatorname{tr}_N)(X)=\frac1N\sum_{i=1}^NX^{ii}\in M_d(\C),
    \qquad\operatorname{tr}_N:=\frac1N\Tr_N .
  \]
  Thus $\Tr_d\bigl(B\pt{X}\bigr)=\ntr(BX)$ for $B\in M_d(\C)$, and
  $\ntr(I_{dN})=d$.
  \item The blockwise transpose is $(X^\Gamma)^{ij}:=X^{ji}$. It preserves the
  Hilbert--Schmidt norm.
  \item Stochastic domination $\xi_N\prec\psi_N$ means
  $\PP(\xi_N>N^\eps\psi_N)\le N^{-D}$ for all $\eps,D>0$ and $N\ge N_0(\eps,D)$, uniformly in
  the indicated parameters. An event holds \emph{with overwhelming probability} if its
  complement has probability $\le N^{-D}$ for every $D$ and large $N$.
  \item $C,c$ denote constants independent of $N$ and of the spectral parameters in the
  stated domains; they may depend on $p$, the linearization, $E$, and the moment bounds.
\end{itemize}

\subsection*{Acknowledgements} We thank Paul Bourgade for helpful conversations. 
A.G. was partially supported by ERC Advanced Grant
“LDRaM” No. 884584. 
J.H. was supported partially by NSF Grant DMS-2337795 and a Sloan Research Fellowship.

\subsection*{AI declaration}
The proof strategy and the preliminary version of this article were developed by the authors. However, we could not prove the condition (S) under general assumptions. ChatGPT 6 Astra and Claude Opus 5.5 suggested the proof of condition (S) for minimal \textcolor{red}{ linearizations }under the only noncomposite assumption, and we thoroughly rewrote it. The authors also used AI tools to help check and write the arguments.

\section{Linearization and the linearized resolvent}\label{sec:linearization}

\subsection{Self-adjoint linearizations}

The polynomial $p$ is studied through its linearization, which is a matrix whose entries are
polynomials of degree at most one in the variable $x=(x_1,\dots,x_k)$. $p$ can be recovered by
the Schur complement formula from its linearization. This turns $H_N$ into a matrix that is linear in the $X_r$, at the
price of a larger dimension $d$. In the following we decompose $\C^d=\C e_1\oplus\C^{d-1}$, where
$e_1=(1,0,\dots,0)^t$, and we write the $d\times d$ linearization matrices in the corresponding block form, and set
$J:=e_1e_1^*\in M_d(\C)$, i.e.\ $J$ has $(1,1)$ entry as $1$ and all other entries $0$.

\begin{definition}[Self-adjoint linearization]\label{def:linearization}
Let $d\in\N$ and let $L\in M_d\bigl(\C\langle x_1,\dots,x_k\rangle\bigr)$ be a matrix
whose entries are polynomials of degree at most one. Let
\begin{equation}\label{eq:lin-block}
  L=\begin{pmatrix}a & b^*\\ b & D\end{pmatrix},
\end{equation}
where $a\in\C\langle x_1,\dots,x_k\rangle$, $b\in\C\langle x_1,\dots,x_k\rangle^{d-1}$, and
$D$ is the lower right $(d-1)\times(d-1)$ submatrix of $L$. We call $L$ a
\emph{self-adjoint linearization} (or simply \emph{linearization}) of $p$ if $L^*=L$ and
\begin{enumerate}[label=(\alph*)]
  \item $D$ is invertible in $M_{d-1}\bigl(\C\langle x_1,\dots,x_k\rangle\bigr)$, i.e.\
  $D^{-1}$ exists and its entries are polynomials;
  \item $p=a-b^*D^{-1}b$.
\end{enumerate}
We call $d$ the \emph{dimension} of the linearization.
\end{definition}

Due to the self-adjointness and since the entries of $L$ have degree at most one, $L$ can be written as
\begin{equation}\label{eq:lin-K}
  L=K_0-\sum_{r=1}^kK_r\,x_r,\qquad K_0,K_1,\dots,K_k\in M_d(\C),\quad K_r^*=K_r .
\end{equation}
We denote by $D_0,D_1,\dots,D_k\in M_{d-1}(\C)$\textcolor{blue}{(resp. $(a_{0},\ldots,a_{k})$, resp. $(b_{0},\ldots, b_{k})$)} the lower right  \textcolor{blue}{(resp. upper left, resp. lower left)} blocks of
$K_0,K_1,\dots,K_k$, so that $D=D_0-\sum_rD_rx_r$. We write $a(x)$, $b(x)$, $D(x)$ when we
want to stress the dependence on $x$, and evaluate these polynomials at tuples of
self-adjoint elements of a unital algebra, such as  $X=(X_1,\dots,X_k)$ or the free
semicircular family $s=(s_1,\dots,s_k)$. (a) and (b) in the \cref{def:linearization} will remain valid after such an
evaluation, since they are identities in $\C\langle x_1,\dots,x_k\rangle$.

For $z\in\C$, let $L(z;x):=L(x)-zJ$ denote the pencil
\begin{equation}\label{eq:schur-form}
  L(x)-zJ=K_0-zJ-\sum_{r=1}^kK_rx_r
  =\begin{pmatrix}a(x)-z & b(x)^*\\ b(x) & D(x)\end{pmatrix}.
\end{equation}
By (a), (b) and the Schur's complement formula, $L(x)-zJ$ is invertible exactly when
$p(x)-z$ is, and then
\begin{equation}\label{eq:schur-11}
  \bigl(L(x)-zJ\bigr)^{-1}_{11}=\bigl(a(x)-z-b(x)^*D(x)^{-1}b(x)\bigr)^{-1}=(p(x)-z)^{-1},
\end{equation}
i.e.\ the $(1,1)$ entry of $(L(x)-zJ)^{-1}$ is the resolvent of $p(x)$.

Condition (a) says that the block $D(x)$ is invertible with a polynomial
inverse. Evaluating $D\,D^{-1}=I$ at $x=0$ shows that $D_0$ is invertible. Since
$D(x)=D_0\bigl(I-\sum_rD_0^{-1}D_rx_r\bigr)$, we have the formal expansion
\begin{equation}\label{eq:D-inverse-series}
  D(x)^{-1}=\sum_{m\ge0}\ \sum_{r_1,\dots,r_m}
  (D_0^{-1}D_{r_1})\cdots(D_0^{-1}D_{r_m})\;x_{r_1}\cdots x_{r_m}\;D_0^{-1},
\end{equation}
so (a) is equivalent to the nilpotency of the matrix family $\{D_0^{-1}D_r\}_{r=1}^k$, i.e., there exists an integer $\nu$ such that every product of $\nu$ matrices from the
family $\{D_0^{-1}D_r\}_{r=1}^k$ is zero.

\begin{example}\label{ex:linearization}
For $p=x_1x_2+x_2x_1$, take $d=3$ and
\[
  L=\begin{pmatrix}0&x_1&x_2\\x_1&0&-1\\x_2&-1&0\end{pmatrix},\qquad
  a=0,\quad b=\begin{pmatrix}x_1\\x_2\end{pmatrix},\quad
  D=\begin{pmatrix}0&-1\\-1&0\end{pmatrix}.
\]
Here $D$ is a constant matrix with $D^{-1}=D$, and $a-b^*D^{-1}b=x_1x_2+x_2x_1$. In the form
\eqref{eq:lin-K}, we have $K_0=-E_{23}-E_{32}$, $K_1=-E_{12}-E_{21}$, $K_2=-E_{13}-E_{31}$.
\end{example}

Several different notions of linearization appear in the literature. In the remainder of this subsection we make some remarks to
describe the relation between \cref{def:linearization} and the linearization used in
the cited results.

\begin{remark}[The linearization of \cite{EKN}]
  The general definition of a linearization in \cite{EKN} requires invertibility of
  $D$ only locally near the origin. Thus $D^{-1}$ may be a rational function,
  whereas \cref{def:linearization}(a) requires a polynomial inverse. For example, let
  $p(x)=1-x$ and let $L=\begin{pmatrix}
    0 & 1-x \\
    1-x & x-1 
  \end{pmatrix}$. Then $D^{-1}(x)=(x-1)^{-1}$, so $L$ is a linearization in the sense
  of \cite{EKN} but does not satisfy \cref{def:linearization}(a).
\end{remark}

\begin{remark}[Equivalence to nilpotent linearizations]\label{rem:EKN-nilpotent}
If we assume $p(0)=1$ as in \cite{EKN}, then a linearization in the sense of
\cref{def:linearization} is exactly a \emph{nilpotent linearization} in the sense of
\cite[Definition~2.4]{EKN}, i.e.\ (i) $K_0$ is invertible, (ii)
$\langle e_1,K_0^{-1}e_1\rangle=1$, and (iii) the family
$\{\pi'K_rK_0^{-1}\pi'\}_{r=1}^k$ is nilpotent, where $\pi:=JK_0^{-1}$ and $\pi':=I-\pi$.
Indeed, \eqref{eq:detK} below with $E=0$ gives $\det K_0=\det D_0\cdot p(0)\neq0$, and
the Schur formula gives $(K_0^{-1})_{11}=p(0)^{-1}=1$. This is (i) and (ii) in their definition. By (ii), $\pi$
is a projection with $\pi'e_1=0$ and $\ran\pi'=\ker\pi=\{K_0u:\ u\in0\oplus\C^{d-1}\}$. For
such $u$ we can write $K_ru=K_0u'+t\,e_1$ with $u'\in0\oplus\C^{d-1}$ and $t\in\C$. Then comparing the
lower $d-1$ components gives $u'_{\rm low}=D_0^{-1}D_ru_{\rm low}$. Hence
$\pi'K_rK_0^{-1}\pi'$ vanishes on $\C e_1$ and, on $\ran\pi'$, is similar to
$D_0^{-1}D_r$ via $u\mapsto K_0u$. So (iii) holds iff $\{D_0^{-1}D_r\}_r$ is nilpotent,
which is equivalent to (a) by \eqref{eq:D-inverse-series}. Conversely, let $L$ be a
nilpotent linearization in the sense of \cite[Definitions~2.1 and~2.4]{EKN}, where it is
only required that $D$ be invertible and $p=a-b^*D^{-1}b$ for all $x$ in a small ball
around $0$. Taking $x=0$ shows that $D_0$ is invertible, so the computation above applies
and (iii) gives the nilpotency of $\{D_0^{-1}D_r\}_r$. By \eqref{eq:D-inverse-series},
$D^{-1}$ is then a polynomial, which is (a), and $p=a-b^*D^{-1}b$ is an identity between
noncommutative polynomials that holds on a neighbourhood of $0$ (for matrix arguments of
every size), hence in $\C\langle x_1,\dots,x_k\rangle$, which is (b).
\end{remark}

\begin{remark}[The linearization of Haagerup--Thorbj{\o}rnsen]\label{rem:HT-linearization}
The proof of norm convergence for polynomials of GUE matrices in \cite{HT}, presented in
\cite[Section~5.5]{AGZ}, uses a linearization that is \emph{not} self-adjoint. One factors
$p=V_1V_2\cdots V_n$ with $V_1\in M_{1\times m}$, $V_2,\dots,V_{n-1}\in M_m$,
$V_n\in M_{m\times1}$, all with entries in $\C\langle x_1,\dots,x_k\rangle$ of degree at
most one \cite[Lemma~5.5.8]{AGZ}, and places the factors cyclically,
\[
  L_{\rm HT}=\begin{pmatrix}
  0&V_1&&\\
  &0&\ddots&\\
  &&\ddots&V_{n-1}\\
  V_n&&&0
  \end{pmatrix}
\]
(block sizes $1,m,\dots,m$). The spectral parameter enters through
$\Lambda=\bigl(\begin{smallmatrix}z&0\\0&I\end{smallmatrix}\bigr)=zJ+(I-J)$, and the
$(1,1)$ entry of $(L_{\rm HT}-\Lambda)^{-1}$ is $(p-z)^{-1}$ \cite[Lemma~5.5.7]{AGZ}. In our
language, $L_{\rm HT}-\Lambda=L'-zJ$ with $L':=L_{\rm HT}-(I-J)$, and
\[
  L'=\begin{pmatrix}0&c^*\\ b&D\end{pmatrix},\qquad
  c^*=(V_1,0,\dots,0),\quad b=(0,\dots,0,V_n)^t,\quad D=-(I-N),
\]
where $N$ carries $V_2,\dots,V_{n-1}$ on the block superdiagonal and is therefore
nilpotent. Hence $D^{-1}=-(I+N+\dots+N^{n-2})$ is a polynomial, which is (a), and
$0-c^*D^{-1}b=V_1V_2\cdots V_n=p$, which is (b) with $b^*$ replaced by $c^*$. What fails is
$L'^*=L'$: since $c\neq b$, the coefficient matrices $a_i$ in
$L_{\rm HT}=a_0+\sum_ia_ix_i$ are not self-adjoint, and the Schwinger--Dyson equation
\cite[(5.5.23)]{AGZ} involves $a_iGa_i$ rather than the completely positive
$a_iGa_i^*$. For norm bounds this is irrelevant, but the present argument uses self-adjointness
throughout: in the Ward identity (\cref{lem:schur}(iii)), in $\Im M\ge0$ and the MDE
theory of \cite{EKN}, and in the Perron--Frobenius step.
A self-adjoint linearization is
obtained from $L'$ by the usual symmetrization: since $p=p^*$,
\[
  \begin{pmatrix}0&\tfrac1{\sqrt2}c^*&\tfrac1{\sqrt2}b^*\\
  \tfrac1{\sqrt2}c&0&D^*\\
  \tfrac1{\sqrt2}b&D&0\end{pmatrix}
\]
satisfies \cref{def:linearization}, with dimension $1+2(d'-1)$ if $L'$ has dimension
$d'$. Indeed, its lower right block has the polynomial inverse
$\bigl(\begin{smallmatrix}0&D^{-1}\\D^{-*}&0\end{smallmatrix}\bigr)$, where
$D^{-*}:=(D^{-1})^*$, and since $c^*D^{-1}b=-p$ and $b^*D^{-*}c=(c^*D^{-1}b)^*=-p^*$, the
Schur complement is $-\frac12\bigl(c^*D^{-1}b+b^*D^{-*}c\bigr)=\frac12(p+p^*)=p$.
\end{remark}

\subsection{Minimal linearization}

A polynomial can have many different linearizations. The standard recursive constructions (first for
monomials, then for linear combinations of monomials) typically produce a large dimension
$d$, which can then be reduced as in \cite[Appendix~A]{EKN}. In our article, we use the following concept of \textcolor{red}{
minimality, }formulated in the standard language of realizations of noncommutative
rational functions. 

Let $m\in\N$, $A_1,\dots,A_k\in M_m(\C)$ and $b,c\in\C^m$. For a word $w=r_1\cdots r_n$
write $A_w=A_{r_1}\cdots A_{r_n}$ ($A_\emptyset=I$). We say a noncommutative rational function $f$
has the \emph{descriptor realization} $(c,A,b)$ of size $m$ if
\[
  f(x)=c^*\Bigl(I-\sum_{r=1}^kA_rx_r\Bigr)^{-1}b .
\]
The realization is \emph{minimal} if its size is the smallest among all descriptor
realizations of $f$. For the nonzero functions considered here, the realization is minimal if and only if it is \emph{controllable} and
\emph{observable}, that is
\[
  \spn\{A_wb\}_w=\C^m,\qquad \bigcap_w\ker(c^*A_w)=\{0\}.
\]
Indeed, failure of controllability permits restriction to 
$\spn\{A_wb\}_w$, and failure of observability permits passage to the quotient by
$\bigcap_w\ker(c^*A_w)$. Both are invariant subspaces, and either operation reduces
the size of realization without changing the represented function. Conversely, under both
conditions we can choose words $v_1,\dots,v_m$ and $w_1,\dots,w_m$ such that the columns
$A_{v_j}b$ and the rows $c^*A_{w_i}$ each form a basis. The matrix
$\bigl(c^*A_{w_i}A_{v_j}b\bigr)_{i,j=1}^m$ then has rank $m$. Its entries are
coefficients of $f$, so every other descriptor realization factors this same matrix
through its state space and consequently has dimension at least $m$. This also
explains the minimality criterion used in \cite[Proposition~A.6]{EKN}.

For $E\neq p(0)$ the matrix \textcolor{red}{$L(0)-EJ= K_0-EJ$ }is invertible, because by \textcolor{red}{applying }the Schur determinant formula
 to \eqref{eq:schur-form} at $x=0$ we get \textcolor{red}{since $D(0)=D_{0}$}
\begin{equation}\label{eq:detK}
  \det(K_0-EJ)=\det D_0\cdot(p(0)-E).
\end{equation}
As $L(E;x)=(K_0-EJ)\bigl(I-\sum_r(K_0-EJ)^{-1}K_rx_r\bigr)$, the identity
\eqref{eq:schur-11} at $z=E$ gives the descriptor realization of size $d$
\begin{equation}\label{eq:reciprocal-realization}
  (p-E)^{-1}=e_1^*\Bigl(I-\sum_r(K_0-EJ)^{-1}K_r\,x_r\Bigr)^{-1}(K_0-EJ)^{-1}e_1,
\end{equation}
with tuple $\bigl((K_0-EJ)^{-1}K_r\bigr)_r$.

We define our minimal linearization as follows. This will be the kind of linearization we will 
work with in the paper.
\begin{definition}[Minimal linearization]\label{def:minimal}
The linearization is \emph{minimal} if the realization \eqref{eq:reciprocal-realization}
is minimal for some $E\neq p(0)$. By \cref{lem:shift} below this then holds for every
$E\neq p(0)$.
\end{definition}

{\color{ForestGreen}
\begin{lemma}[Minimality does not depend on the level]\label{lem:shift}
If \eqref{eq:reciprocal-realization} is minimal for some $E_0\neq p(0)$, it is minimal for
every $E\neq p(0)$.
\end{lemma}
\begin{proof}
Fix $E_0, E \neq p(0)$. By~\eqref{eq:detK}, both $K_0 - E_0 J$ and $K_0 - EJ$ are invertible.
 Let $A_r := (K_0 - E_0 J)^{-1} K_r$, $u := (K_0 - E_0 J)^{-1} e_1$ for level $E_0$, and $\widetilde{A}_r := (K_0 - EJ)^{-1} K_r$, $\widetilde{u} := (K_0 - EJ)^{-1} e_1$ for level $E$. We first relate the two realizations via a rank-one update. Since $J = e_1 e_1^*$ and $(K_0 - E_0 J) u = e_1$, we have $K_0 - EJ = (K_0 - E_0 J)\bigl(I - (E - E_0) u e_1^*\bigr)$. By~\eqref{eq:schur-11} at $x = 0$, $z = E_0$, we have $e_1^* u = ((K_0 - E_0 J)^{-1})_{11} = (p(0) - E_0)^{-1}$, so $1 - (E - E_0) e_1^* u = (p(0) - E)/(p(0) - E_0) \neq 0$. Setting $\gamma := (E - E_0)/(1 - (E - E_0) e_1^* u)$, direct multiplication gives $\bigl(I - (E - E_0) u e_1^*\bigr)^{-1} = I + \gamma u e_1^*$, whence $(K_0 - EJ)^{-1} = (I + \gamma u e_1^*)(K_0 - E_0 J)^{-1}$. Multiplying on the right by $K_r$ and $e_1$ yields
\[
  \widetilde{A}_r = (I + \gamma u e_1^*) A_r,
  \qquad
  \widetilde{u} = (1 + \gamma e_1^* u) u = \frac{p(0) - E_0}{p(0) - E}\, u.
\]

We now show that the controllable subspaces $\mathcal{C}_0 := \operatorname{span}\{A_w u\}_w$ and $\mathcal{C}_E := \operatorname{span}\{\widetilde{A}_w \widetilde{u}\}_w$, as well as the row spaces $\mathcal{O}_0 := \operatorname{span}\{e_1^* A_w\}_w$ and $\mathcal{O}_E := \operatorname{span}\{e_1^* \widetilde{A}_w\}_w$, coincide. We prove by induction on $|w|$ that $\widetilde{A}_w \widetilde{u} \in \mathcal{C}_0$ and $e_1^* \widetilde{A}_w \in \mathcal{O}_0$ for every word $w$. The base case $w = \emptyset$ holds since $\widetilde{u} \in \mathbb{C} u \subseteq \mathcal{C}_0$ and $e_1^* \in \mathcal{O}_0$. For any word $w$ and $r \in \{1, \dots, k\}$,
\begin{align*}
  \widetilde{A}_{rw} \widetilde{u}
  &= (I + \gamma u e_1^*) A_r \widetilde{A}_w \widetilde{u}
   = A_r (\widetilde{A}_w \widetilde{u}) + \gamma (e_1^* A_r \widetilde{A}_w \widetilde{u})\, u, \\
  e_1^* \widetilde{A}_{wr}
  &= (e_1^* \widetilde{A}_w)(I + \gamma u e_1^*) A_r
   = (e_1^* \widetilde{A}_w) A_r + \gamma (e_1^* \widetilde{A}_w u)\, e_1^* A_r.
\end{align*}
By the induction hypothesis, $\widetilde{A}_w \widetilde{u} \in \mathcal{C}_0$ and $e_1^* \widetilde{A}_w \in \mathcal{O}_0$. Since $\mathcal{C}_0$ contains $u$ and is invariant under left multiplication by $A_r$, while $\mathcal{O}_0$ contains $e_1^*$ and is invariant under right multiplication by $A_r$, we obtain $\widetilde{A}_{rw} \widetilde{u} \in \mathcal{C}_0$ and $e_1^* \widetilde{A}_{wr} \in \mathcal{O}_0$. Thus $\mathcal{C}_E \subseteq \mathcal{C}_0$ and $\mathcal{O}_E \subseteq \mathcal{O}_0$. Interchanging the symmetric roles of $E_0$ and $E$ gives $\mathcal{C}_E = \mathcal{C}_0$ and $\mathcal{O}_E = \mathcal{O}_0$, the latter implying $\bigcap_w \ker(e_1^* \widetilde{A}_w) = \bigcap_w \ker(e_1^* A_w)$. Hence~\eqref{eq:reciprocal-realization} is controllable and observable, and therefore minimal, at level $E$ if and only if it is at level $E_0$.
\end{proof}

\begin{lemma}[No common kernel]\label{lem:no-common-kernel}
Assume the linearization is minimal and $p$ is nonconstant. Then
$\bigcap_{r=1}^k\ker K_r=\{0\}$.
\end{lemma}

\begin{proof}
Let $\mathcal K:=\bigcap_r\ker K_r$. By \cref{def:minimal}, there is $E_0\neq p(0)$ such
that \eqref{eq:reciprocal-realization} at level $E_0$ is minimal, hence observable. Let
$A_r:=(K_0-E_0J)^{-1}K_r$. Let $w\in\mathcal K$ with $e_1^*w=0$. Then $A_rw=0$ for all
$r$, so $e_1^*A_uw=0$ for every word $u$. Observability gives $w=0$. So $w\mapsto e_1^*w$ is injective on
$\mathcal K$, and $\dim\mathcal K\le1$.

Now we suppose $\mathcal K\neq\{0\}$. If $d=1$, then all $K_r=0$, so $L$  is
constant. This contradicts the assumption that $p$ is not a constant.. Let $d\ge2$. By the first paragraph we can pick
$\psi=(1,t)\in\mathcal K$ with $t\in\C^{d-1}$. Write
$K_r=\bigl(\begin{smallmatrix}\alpha_r&\beta_r^*\\\beta_r&D_r\end{smallmatrix}\bigr)$. The
lower block of $K_r\psi=0$ reads $\beta_r=-D_rt$, so $\beta_r^*=-t^*D_r$ since $D_r$ is
self-adjoint. The family $\{D_0^{-1}D_r\}_r$ is jointly nilpotent by
\cref{def:linearization}(a), so there is $v\in\C^{d-1}\setminus\{0\}$ with
$D_0^{-1}D_rv=0$, i.e.\ $D_rv=0$, for all $r$. Then
\[
  K_r\begin{pmatrix}0\\v\end{pmatrix}
  =\begin{pmatrix}\beta_r^*v\\D_rv\end{pmatrix}
  =\begin{pmatrix}-t^*D_rv\\0\end{pmatrix}=0
  \qquad\text{for all }r .
\]
So $(0,v)$ is a nonzero element of $\mathcal K$ with $e_1^*(0,v)=0$, contradicting the
first paragraph.
\end{proof}
}

Every linearization of $p$ of dimension $d'$ gives, by the same construction, a descriptor
realization of $(p-E)^{-1}$ of size $d'$. Hence a minimal linearization has the smallest
dimension among all linearizations of $p$, i.e.\ it is also minimal in the sense of
\cite[Definition~2.2]{EKN}.
{\color{blue}Conversely, the end of the proof of \cite[Lemma~A.7]{EKN} shows that, after
the normalization $p(0)=1$ used in the proof of \cref{prop:existence-lin} below, the
smallest dimension of a linearization of $p$ equals the smallest size of a descriptor
realization of $p^{-1}$. Hence the two notions of minimality coincide.}

{\color{blue}
\begin{proposition}[Existence]\label{prop:existence-lin}
Every self-adjoint  polynomial $p$ has a linearization in the sense of \cref{def:linearization}
which is minimal in the sense of \cref{def:minimal}, with real symmetric $K_r$ if $p$
has real coefficients.
\end{proposition}

\begin{proof}
Replacing $p$ by $(p-p(0)+c)/c$ with real $c\neq0$, we may assume $p(0)=1$; the inverse
change replaces a pencil $L$ by $cL+(p(0)-c)J$, only shifts and rescales the level $E$,
and preserves self-adjointness, the polynomial inverse of the auxiliary block, and
descriptor minimality (\cref{lem:shift}). Let $L$ be the self-adjoint linearization
produced by \cite[Lemma~A.7]{EKN}. By \cite[(A.22)]{EKN}, its realization
\eqref{eq:reciprocal-realization} at $E=0$ (up to conjugation by $K_0$) is controllable
and observable, so $L$ is minimal in the sense of \cref{def:minimal}. By
\cite[Lemma~3.2]{EKN}, whose proof of properties (i)--(ii) uses
\cite[(A.12), (A.18), (A.23)]{EKN} and therefore applies to this output, $L$ is
nilpotent, hence satisfies \cref{def:linearization} by \cref{rem:EKN-nilpotent}.
If $p$ has real coefficients, all steps of \cite[Appendix~A]{EKN} can be carried out
over $\R$: the initial construction, the spans, the orthogonal projections and the Gram
matrices are real, and the unitary $W$ of \cite[Lemma~A.7]{EKN} can be chosen real
orthogonal by extending its prescribed real unit first column to a real orthonormal
basis. The resulting coefficient matrices are real symmetric.
\end{proof}
}

Minimality is used only in \cref{sec:S}, to verify a stability condition (S) which we will define later. In the rest of the article we will fix such a minimal linearization.

\subsection{The linearized resolvent}

Set
\[
  W:=\sum_{r=1}^kK_r\otimes X_r,\qquad L_N(z):=(K_0-zJ)\otimes I_N-W .
\]
That is, $L_N(z)$ is the pencil \eqref{eq:schur-form} evaluated at $x=X$, a constant
coefficient $K\in M_d(\C)$ becoming $K\otimes I_N$ and $K\,x_r$ becoming $K\otimes X_r$.
$W$ is the random part of the pencil and is linear in the $X_r$.
Define the \emph{linearized resolvent} and its partial trace as
\[
  R(z):=L_N(z)^{-1}\in M_{dN}(\C),\qquad G(z):=\pt{R(z)}\in M_d(\C).
\]
The following lemma expresses $R$ in terms of the spectral decomposition of $H_N$.

\begin{lemma}[Schur decomposition]\label{lem:schur}
Put
\[
  V:=\begin{pmatrix}I_N\\-D(X)^{-1}b(X)\end{pmatrix}\in\C^{dN\times N},\qquad
  R_\infty:=\begin{pmatrix}0&0\\0&D(X)^{-1}\end{pmatrix}\in M_{dN}(\C),
\]
where $X=(X_1,\dots,X_k)$ and the block decomposition is $\C^{dN}=\C^N\oplus\C^{(d-1)N}$.
Both are polynomials in $X$ and do not depend on $z$. For $z\notin\R$, with $\eta=\Im z$:
\begin{enumerate}[label=(\roman*)]
  \item $R(z)=R_\infty+V\,(H_N-z)^{-1}\,V^*$.
  \item $R_\infty=R_\infty^*$, $\ R_\infty J=JR_\infty=0$, $\ V^*JV=I_N$. The first
  diagonal block of $R(z)$ is $(H_N-z)^{-1}$; in particular
  $G_{11}(z)=\frac1N\Tr_N(H_N-z)^{-1}$.
  \item (Ward identity)
  $\Im R(z)=\eta\,R(z)JR(z)^*=\eta\,R(z)^*JR(z)=V\,\Im(H_N-z)^{-1}\,V^*$.
  \item (Resolvent identity) $R(z)-R(w)=(z-w)R(z)JR(w)$ and $\partial_zR(z)=R(z)JR(z)$.
  \item (Spectral decomposition) With the \emph{lifted eigenvectors} $v_\ell:=Vu_\ell$,
  \[
    R(z)=R_\infty+\sum_{\ell=1}^N\frac{v_\ell v_\ell^*}{\lambda_\ell-z},\qquad
    R(z)JR(z)=\sum_{\ell=1}^N\frac{v_\ell v_\ell^*}{(\lambda_\ell-z)^2},\qquad
    \langle v_\ell,Jv_{\ell'}\rangle=\delta_{\ell\ell'} .
  \]
  \item (Ward inequality) On the event $\{\max_r\|X_r\|\le C_0\}$ we have
  $\|R_\infty\|+\|V\|\le C$, and for $\eta>0$
  \[
    R(z)R(z)^*\le C+\frac{C}{\eta}\Im R(z),\qquad
    R(z)^*R(z)\le C+\frac{C}{\eta}\Im R(z).
  \]
  For $\eta<0$ the same holds with $\eta$ and $\Im R(z)$ replaced by $|\eta|$ and
  $-\Im R(z)$ (note $-\Im R(z)\ge0$ then).
\end{enumerate}
\end{lemma}

\begin{proof}
(i) is the block inversion formula for \eqref{eq:schur-form} evaluated at $x=X$. With
$H_N-z=a(X)-z-b(X)^*D(X)^{-1}b(X)$, we have
\[
  L_N(z)^{-1}=\begin{pmatrix}0&0\\0&D(X)^{-1}\end{pmatrix}
  +\begin{pmatrix}I\\-D(X)^{-1}b(X)\end{pmatrix}(H_N-z)^{-1}
  \begin{pmatrix}I&-b(X)^*D(X)^{-1}\end{pmatrix}.
\]
(ii) follows by inspection. For (iii), \textcolor{red}{observe that  }$\Im R=V\Im(H_N-z)^{-1}V^*$ according to (i), and
$\Im(H_N-z)^{-1}=\eta(H_N-z)^{-1}(H_N-\bar z)^{-1}$. Using (ii),
\[
  RJR^*=\bigl(R_\infty+V(H_N-z)^{-1}V^*\bigr)J\bigl(R_\infty+V(H_N-\bar z)^{-1}V^*\bigr)
  =V(H_N-z)^{-1}(H_N-\bar z)^{-1}V^*,
\]
and similarly for $R^*JR$. (iv): $L_N(w)-L_N(z)=(z-w)J$, so
$R(z)-R(w)=R(z)(L_N(w)-L_N(z))R(w)=(z-w)R(z)JR(w)$. (v) is (i) and (iv) with the
spectral decomposition of $(H_N-z)^{-1}$, and $\langle v_\ell,Jv_{\ell'}\rangle
=\langle u_\ell,V^*JVu_{\ell'}\rangle=\delta_{\ell\ell'}$.
(vi): $R_\infty$ and $V$ are polynomials in $X$, so they are bounded when $\|X_r\|\le C_0$.
Then
\[
  \begin{aligned}
  RR^*&\le2R_\infty^2+2V(H_N-z)^{-1}(V^*V)(H_N-\bar z)^{-1}V^*\\
  &\le C+C\,V(H_N-z)^{-1}(H_N-\bar z)^{-1}V^*=C+\frac{C}{\eta}\Im R .
  \end{aligned}
\]
The same argument works for $R^*R$, since $(H_N-z)^{-1}$ is normal.
\end{proof}

\begin{remark}
\begin{enumerate}
  \item The matrix $R_\infty=\lim_{|z|\to\infty}R(z)$ is the \emph{background}. It is
  self-adjoint and independent of $z$, so it drops out of $\Im R$, of $RJR$, and of all
  differences $R(z)-R(w)$.
  \item The lifted eigenvectors $v_\ell$ are not orthonormal in $\C^{dN}$; they satisfy
  $\langle v_\ell,Jv_{\ell'}\rangle=\delta_{\ell\ell'}$, i.e.\ their first internal
  components $u_\ell$ are orthonormal. Their norms are bounded by \textcolor{blue}{$\|V\|$.
  \item By the standard norm bound for Wigner matrices, \color{blue}{(see e.g.  \cite[Theorem~7.3]{EKYY} ) }, $\max_r\|X_r\|\le C_0$ holds
  with overwhelming probability for $C_0$ large. }\end{enumerate} 
\end{remark}

\section{Deterministic analysis}\label{sec:deterministic}

We introduce the matrix Dyson equation and the regularity conditions (R) and (S),
derive the stability estimates used in the probabilistic analysis, and prove that
these conditions hold outside a finite set of energies when $p$ is noncomposite
(\cref{prop:generic}).

\subsection{The matrix Dyson equation}

Let
\begin{align}\label{e:defS}
  \cS[B]:=\sum_{r=1}^kK_rBK_r,\qquad B\in M_d(\C),
\end{align}
and define the deterministic approximation of $G(z)=\pt{R(z)}$ by
\[
  M(z):=(\mathrm{id}_d\otimes\tau)\bigl[L(z;s)^{-1}\bigr],\qquad z\in\C\setminus\R,
\]
where  \textcolor{blue}{$L(z;x):=L(x)-zJ=K_0-zJ-\sum_{r=1}^kK_rx_r
$} and $s=(s_1,\dots,s_k)$ is the free semicircular family. Note that $\cS$ is symmetric
for the bilinear pairing $(X,Y)\mapsto\Tr_d(XY)$: $\Tr_d(X\cS[Y])=\Tr_d(\cS[X]Y)$.

\begin{lemma}[MDE]\label{lem:mde}
\begin{enumerate}[label=(\roman*)]
  \item $M$ is analytic on $\C\setminus\R$, $M(\bar z)=M(z)^*$, and $\Im M(z)\ge0$ for
  $\Im z>0$.
  \item $M_{11}(z)=\int\frac{\mu_p(dx)}{x-z}$.
  \item $M(z)$ is invertible and solves the MDE
  \begin{equation}\label{eq:mde}
    M(z)^{-1}=K_0-zJ-\cS[M(z)].
  \end{equation}
  \item As $|z|\to\infty$,\color{blue}{
  \[
    M(z)= M_{\infty}+O(|z|^{-1}),\qquad M_{\infty}:= \begin{pmatrix}0&0\\0&(\mathrm{id}\otimes\tau)[D(s)^{-1}]\end{pmatrix}
  \]}
  and the matrix $(\mathrm{id}\otimes\tau)[D(s)^{-1}]$ is self-adjoint.
\end{enumerate}
\end{lemma}

\begin{proof}
Applying the Schur decomposition of \cref{lem:schur} to the free semicircular family
$s$ gives $L(z;s)^{-1}=R_\infty(s)+V(s)(p(s)-z)^{-1}V(s)^*$ with bounded
$z$-independent operators $R_\infty(s)=R_\infty(s)^*$ and $V(s)$. Applying $\mathrm{id}\otimes\tau$ we get (i), (ii)
and (iv). For (iii), first take $|z|$ sufficiently large and insert the series
$(p(s)-z)^{-1}=-\sum_{n\ge0}z^{-n-1}p(s)^n$ into the Schur formula. As $D^{-1}$ is polynomial, the factors
$R_\infty(s)$ and $V(s)$ are polynomials in $s$ .
The resulting series and its free difference quotients converge in norm: differentiating
$p(s)^n$ gives $n$ terms, each bounded by a fixed constant times $\|p(s)\|^{n-1}$.
Thus the semicircular integration-by-parts formula applies term by term. The inverse
rule, obtained by applying the free difference quotient to $L(z;s)L(z;s)^{-1}=I$,
inserts $K_r$ between the two inverse factors and gives
$(\mathrm{id}\otimes\tau)[(K_r\otimes s_r)L(z;s)^{-1}]=K_rM(z)K_rM(z)$.
Applying $\mathrm{id}\otimes\tau$ to $L(z;s)L(z;s)^{-1}=I$ now yields
$(K_0-zJ-\cS[M])M=I_d$. Analyticity extends this identity to each half plane, and a right
inverse of a $d\times d$ matrix is a two-sided inverse. This is the free
Schwinger--Dyson equation, see also \cite[Section~4]{EKN}.
\end{proof}

The spectral parameter enters \eqref{eq:mde} through the rank-one matrix $J$.
Differentiating the equation gives
\begin{equation}\label{eq:mde-derivative}
  M'(z)-M(z)\cS[M'(z)]M(z)=M(z)JM(z).
\end{equation}
Subtracting \eqref{eq:mde} at two points $z_1,z_2$ and writing $M_j=M(z_j)$ gives
\begin{equation}\label{eq:mde-difference}
  (M_1-M_2)-M_1\cS[M_1-M_2]M_2=(z_1-z_2)M_1JM_2 .
\end{equation}
Indeed $M_1-M_2=M_1(M_2^{-1}-M_1^{-1})M_2$ and
$M_2^{-1}-M_1^{-1}=(z_1-z_2)J+\cS[M_1-M_2]$.

\subsection{Stability operators and the conditions (R), (S)}\label{s:defRS}

For $z_1,z_2\in\C\setminus\R$, we define the linear maps on $M_d(\C)$
\[
  \cB_{z_1,z_2}[X]:=X-M(z_1)\cS[X]M(z_2),\qquad \cB_z:=\cB_{z,z},
\]
and abbreviate $\cB_{1,2}:=\cB_{z_1,z_2}$. Their transpose with respect to the pairing
$\Tr_d(XY)$ is
\begin{equation}\label{eq:B-transpose}
  \cB^t_{z_1,z_2}[C]=C-\cS[M(z_2)CM(z_1)],\qquad
  \Tr_d\bigl(C\,\cB_{z_1,z_2}[X]\bigr)=\Tr_d\bigl(\cB^t_{z_1,z_2}[C]\,X\bigr).
\end{equation}

\begin{definition}[Conditions (R) and (S)]\label{def:RS}
Let $E$ be a bulk energy.
\begin{itemize}
\item[\textbf{(R)}] There are an open interval $I\ni E$ and $C<\infty$ such that
\[
  \|M(z)\|+\|\cB_z^{-1}\|+\frac{\|M(z)^{-1}\|}{1+|z|}\le C\qquad
  \text{for all } \Re z\in I,\ \Im z>0 .
\]
\end{itemize}
Under (R) the boundary values $M_\pm(x):=M(x\pm\ii0)$ exist for $x\in I$
(\cref{lem:boundary}), and $M_-(x)=M_+(x)^*$. Write
\[
  Q_x:=\Im M_+(x)=\frac{M_+(x)-M_-(x)}{2\ii}\ \ge0,\qquad
  q_x:=(Q_x)_{11}=\Tr_d(JQ_x),\qquad
  C_x:=\cS[Q_x]\,Q_x .
\]
\begin{itemize}
\item[\textbf{(S)}] The two boundary stability operators
\[
  X\mapsto X-M_+(E)\cS[X]M_-(E),\qquad X\mapsto X-M_-(E)\cS[X]M_+(E)
\]
both have kernel exactly $\C Q_E$ with $Q_E>0$ and $\Tr_dC_E>0$.
\end{itemize}
We denote these two operators by $\cB_{E+\ii0,E-\ii0}$ and $\cB_{E-\ii0,E+\ii0}$,
respectively.
\end{definition}

The main result of this section is that (R) and (S) fail only at finitely many energies
when $p$ is noncomposite. It is proved at the end of \cref{sec:S}.

\begin{proposition}[(R) and (S) are generic]\label{prop:generic}
Let $p$ be noncomposite, and fix a minimal linearization of $p$
(\cref{prop:existence-lin}). There is a finite set $\mathcal E_p\subset\R$ such that (R)
and (S) hold at every bulk energy $E\notin\mathcal E_p$.
\end{proposition}

\begin{remark}\label{rem:RS}
\begin{enumerate}
  \item Condition (R) controls the one-point stability operator and includes the bound
  on $M^{-1}$ required for the local law of \cite{EKN}, which we will use later.
  \item Under (R), the operators $\cB_{E+\ii0,E+\ii0}$ and $\cB_{E-\ii0,E-\ii0}$ are
  automatically invertible. The only possible two-point instability
  is for spectral parameters in different half planes, and we always have
  $Q_E\in\ker\cB_{E+\ii0,E-\ii0}\cap\ker\cB_{E-\ii0,E+\ii0}$ (\cref{lem:boundary}). Thus
  (S) requires these kernels to be one-dimensional.
  \item The condition $\Tr_dC_E>0$ gives a nonzero pairing between the right null vector
  $Q_E$ and the left null vector $\cS[Q_E]$ of each boundary stability operator.
  \item The regular two-point stability estimates follow from (R) and (S), as proved
  in \cref{lem:two-point}.
\end{enumerate}
\end{remark}

After shrinking $I$ around $E$, we can assume $\inf_{x\in I}q_x>0$. Indeed,
$q_E=\pi\rho(E)>0$ because $E$ is a bulk energy, and $q_x$ is continuous by
\cref{lem:boundary}.

\begin{definition}[Regular observables]\label{def:regular}
For $x\in I$ and $B\in M_d(\C)$, set
\[
  \theta_x(B):=\frac{\Tr_d(Q_xB)}{q_x},\qquad B^\circ_x:=B-\theta_x(B)\,J .
\]
$B$ is \emph{regular at $x$} if $\Tr_d(Q_xB)=0$, i.e.\ $B=B^\circ_x$. Since
$\Tr_d(Q_xJ)=q_x$, $B^\circ_x$ is always regular.
\end{definition}

The regular part is obtained by subtracting a multiple of $J$, the matrix multiplying
the spectral parameter in the linearized resolvent.

\subsection{Consequences of (R) and (S)}

\begin{lemma}[Boundary values]\label{lem:boundary}
Assume (R) at $E$, with interval $I$ as defined in \cref{def:RS}. Then we have
\begin{enumerate}[label=(\roman*)]
  \item $\|M(x+\ii\eta)-M_+(x)\|\le C\eta$ when $x\in I$ and $0<\eta\le1$. $M_+$ is real
  analytic on $I$, satisfies \color{blue}{ the boundary MDE
  $$M_+(x)^{-1}=K_0-xJ-\cS[M_+(x)],$$} and the operators
  $X\mapsto X-M_\pm(x)\cS[X]M_\pm(x)$ (same sign) are invertible with inverses bounded by $C$.
  \item For $x\in I$,
  \begin{equation}\label{eq:density-identity}
    Q_x=M_+(x)\,\cS[Q_x]\,M_-(x)=M_-(x)\,\cS[Q_x]\,M_+(x).
  \end{equation}
  In particular $Q_x$ lies in the kernels of $\cB_{x+\ii0,x-\ii0}$ and $\cB_{x-\ii0,x+\ii0}$.
  \item $q_x=\pi\rho(x)$.
\end{enumerate}
\end{lemma}

\begin{proof}
(i) By \eqref{eq:mde-derivative} and (R), $\|M'(z)\|\le C$ on the strip, so $M$ is
uniformly Lipschitz and has a continuous extension $M_+$ to the $I$ on the real axis , which satisfies the MDE
. The operator
$X\mapsto X-M_+\cS[X]M_+$ is a limit of operators with uniformly bounded inverses, hence it's
invertible. For the analyticity of $M_+$, the derivative of $T\mapsto(K_0-xJ-\cS[T])T-I$ at $T=M_+(x)$
is $Y\mapsto M_+^{-1}(Y-M_+\cS[Y]M_+)$, which is invertible, and then the analytic implicit function
theorem gives an analytic solution near $x$ that coincides with $M$ on $\C_+$. The lower
half plane follows from $M(\bar z)=M(z)^*$.

(ii) Subtracting the boundary MDEs of $M_+$ and $M_-$ gives $M_+^{-1}-M_-^{-1}=-\cS[M_+-M_-]=-2\ii\cS[Q_x]$.
Multiplying by $M_+$ on the left and $M_-$ on the right gives
$M_--M_+=-2\ii M_+\cS[Q_x]M_-$, i.e.\ the first identity, and multiplying by $M_-$ on the left
and $M_+$ on the right gives the second.

(iii) $q_x=\Im M_{+,11}(x)=\pi\rho(x)$ by \cref{lem:mde}(ii).
\end{proof}

The next lemma contains all deterministic stability estimates that are used later. Part
(iii) is what makes regular observables useful, and part (v) is the scalar trace identity
that replaces regularity in the two-resolvent law when $z_1,z_2$ are in different half
planes.

\begin{lemma}[Two-point stability]\label{lem:two-point}
Assume (R) and (S) at $E$. There are a closed interval $I_0\ni E$ (with $E$ in its
interior), $\eta_0>0$ and $C<\infty$ such that (R) and (S) hold at every $x\in I_0$, and the
following holds uniformly in $x\in I_0$ and in $z_1,z_2$ with
\[
  \Re z_1=\Re z_2=x,\qquad 0<|\Im z_1|,|\Im z_2|\le\eta_0 .
\]
Let $\eta_j:=|\Im z_j|$, $M_j=M(z_j)$, and $M^{(A)}_{1,2}:=\cB_{1,2}^{-1}[M_1AM_2]$.
\begin{enumerate}[label=(\roman*)]
  \item If $z_1,z_2$ are in the same half plane, then $\|\cB_{1,2}^{-1}\|\le C$.
  \item If $z_1,z_2$ are in different half planes, then $\|\cB_{1,2}^{-1}\|\le C/(\eta_1+\eta_2)$.
  \item (Regular observables) If $A$ and \textcolor{red}{$X$ are regular at $x$,} then
  \[
    \|M^{(A)}_{1,2}\|\le C\|A\|,\qquad \|(\cB^t_{1,2})^{-1}[X]\|\le C\|X\|.
  \]
  \item (Stability up to the trace) For every $X\in M_d(\C)$,
  $\ \|X\|\le C\bigl(\|\cB_{1,2}[X]\|+|\Tr_d(JX)|\bigr)$.
  \item (Trace identity) For every $A$,
  \[
    \Tr_d\bigl(JM^{(A)}_{1,2}\bigr)=\Tr_d\Bigl(A\,\frac{M_1-M_2}{z_1-z_2}\Bigr).
  \]
  When $z_1=z_2=z$, the divided difference is interpreted as $M'(z)$.
\end{enumerate}
\end{lemma}

\begin{proof}
\emph{ The boundary operator.} Fix $x\in I$ and write $M_\pm=M_\pm(x)$, $Q=Q_x$.
By \eqref{eq:B-transpose} and \eqref{eq:density-identity},
\[
  \cB^t_{x+\ii0,x-\ii0}\bigl[\cS[Q]\bigr]=\cS[Q]-\cS\bigl[M_-\cS[Q]M_+\bigr]=\cS[Q]-\cS[Q]=0,
\]
and similarly for $\cB^t_{x-\ii0,x+\ii0}$. So $Q$ is a right null vector and $\cS[Q]$ is a
left null vector of both two boundary operators $\cB_{x\pm\ii0,x\mp\ii0}$, and
$\Tr_d(\cS[Q]Q)=\Tr_dC_x$. When $x=E$, (S) says that the kernel is $\C Q$,
so $0$ is an eigenvalue of $\mathcal{B}$ with geometric multiplicity $1$. Actually the algebrac multplicity of 
$0$ is also $1$, because if it's larger than one then the Jordan block corresponding to $0$ will have the size larger than $1$,
then we can find a generalized eigenvector $Y$ such that $\cB[Y]=Q$. However due to $\Tr_d C_E>0$ such a $Y$ doesn't exist, because
if $\cB_{E+\ii0,E-\ii0}[Y]=Q$, pairing with $\cS[Q]$ would give
$0=\Tr_d(\cS[Q]Q)=\Tr_dC_E$. So $0$ is an algebraically simple eigenvalue of
$\cB_{E\pm\ii0,E\mp\ii0}$, with Riesz projection and transposed projection
\begin{equation}\label{eq:Pi0}
  \Pi_0[X]=\frac{\Tr_d(\cS[Q]\,X)}{\Tr_dC_x}\,Q,\qquad
  \Pi_0^t[C]=\frac{\Tr_d(C\,Q)}{\Tr_dC_x}\,\cS[Q].
\end{equation}
All other eigenvalues are nonzero. Since $M_\pm(x)$ depends continuously on $x$, we can
choose a closed interval $I_0\ni E$ and $c_0>0$ such that for every $x\in I_0$ we have that the
boundary operators $\cB_{x\pm\ii0,x\mp\ii0}$ have exactly one eigenvalue  in $\{|\lambda|<2c_0\}$, $\Tr_dC_x>0$ and $q_x>0$. Since $Q_x$ is in the
kernel, that eigenvalue is $0$. So (S) holds on $I_0$, and \eqref{eq:Pi0} is the Riesz
projection at every $x\in I_0$.

\emph{Same half plane.} Say $\Im z_1,\Im z_2>0$. By \cref{lem:boundary}(i),
$\|M_j-M_+(x)\|\le C\eta_j$, so $\cB_{1,2}$ differs from $X\mapsto X-M_+\cS[X]M_+$ by
at most $C(\eta_1+\eta_2)$ in norm. The latter map has a bounded inverse uniformly on $I_0$,
so (i) holds for small $\eta_0$. The lower half plane is the same with $M_-$.

\emph{Different half planes.} Say $\Im z_1>0>\Im z_2$ , and for the
other case is the same with $+$ and $-$ exchanged. Then $\cB_{1,2}$ differs from
$\cB_{x+\ii0,x-\ii0}$ by at most $C(\eta_1+\eta_2)$. By analytic perturbation theory, when
$\eta_1+\eta_2$ is small, the  $\cB_{1,2}$ has exactly one eigenvalue $\lambda$ in
$\{|\lambda|<c_0\}$, and its Riesz projection $\Pi$ satisfies $\|\Pi-\Pi_0\|\le C(\eta_1+\eta_2)$.
The restriction of $\cB_{1,2}$ on the subspace $\ran(1-\Pi)$ has a uniformly bounded inverse,
since the boundedness has already held at $\eta=0$ and it still holds under a small perturbation.
First-order perturbation theory for a simple eigenvalue gives
\[
  \lambda=\frac{\Tr_d\bigl(\cS[Q]\,\cB_{1,2}[Q]\bigr)}{\Tr_dC_x}+O\bigl((\eta_1+\eta_2)^2\bigr).
\]
To compute the numerator above we use \eqref{eq:mde-difference}, that is,
$\cB_{1,2}[M_1-M_2]=(z_1-z_2)M_1JM_2$. Here $z_1-z_2=\ii(\eta_1+\eta_2)$ and
$M_1-M_2=M_+-M_-+O(\eta_1+\eta_2)=2\ii Q+O(\eta_1+\eta_2)$. When we pair with $\cS[Q]$,
the $O(\eta_1+\eta_2)$ part only contributes $O((\eta_1+\eta_2)^2)$, because
$\cB_{1,2}^t\bigl[\cS[Q]\bigr]=\cB^t_{x+\ii0,x-\ii0}\bigl[\cS[Q]\bigr]+O(\eta_1+\eta_2)
=O(\eta_1+\eta_2)$. Hence
\[
  2\ii\,\Tr_d\bigl(\cS[Q]\,\cB_{1,2}[Q]\bigr)
  =\ii(\eta_1+\eta_2)\,\Tr_d\bigl(\cS[Q]M_+JM_-\bigr)+O\bigl((\eta_1+\eta_2)^2\bigr)
  =\ii(\eta_1+\eta_2)\,q_x+O\bigl((\eta_1+\eta_2)^2\bigr),
\]
where we used $\Tr_d(\cS[Q]M_+JM_-)=\Tr_d(M_-\cS[Q]M_+\,J)=\Tr_d(QJ)=q_x$ by
\eqref{eq:density-identity}. Therefore
\begin{equation}\label{eq:small-eigenvalue}
  \lambda=\frac{q_x}{2\Tr_dC_x}\,(\eta_1+\eta_2)+O\bigl((\eta_1+\eta_2)^2\bigr),
  \qquad
  \cB_{1,2}^{-1}=\lambda^{-1}\Pi+O(1).
\end{equation}
Since $q_x/\Tr_dC_x\ge c>0$ on $I_0$, this proves (ii).

\emph{Regular observables.} Let $A$ be regular at $x$. By \eqref{eq:Pi0} and
\eqref{eq:density-identity},
\[
  \Pi_0[M_+AM_-]=\frac{\Tr_d(\cS[Q]M_+AM_-)}{\Tr_dC_x}\,Q
  =\frac{\Tr_d(M_-\cS[Q]M_+\,A)}{\Tr_dC_x}\,Q=\frac{\Tr_d(QA)}{\Tr_dC_x}\,Q=0 .
\]
So $\|\Pi[M_1AM_2]\|\le C(\eta_1+\eta_2)\|A\|$, and then \eqref{eq:small-eigenvalue} gives
$\|\cB_{1,2}^{-1}[M_1AM_2]\|\le C\|A\|$. The same argument for $\cB_{1,2}^t$, whose Riesz projection near $0$ is within
$C(\eta_1+\eta_2)$ of $\Pi_0^t$, and $\Pi_0^t[C]=0$ for regular $C$, gives the second bound.
In the same half plane, (iii) follows from (i).

\emph{Stability up to the trace.} In the same half plane (iv) follows from (i).
In different half planes, we consider the boundary map
$X\mapsto\bigl(\cB_{x+\ii0,x-\ii0}[X],\Tr_d(JX)\bigr)$. It is injective, because if the first
component vanishes then $X=aQ_x$, and then $\Tr_d(JX)=aq_x$, which vanishes only if $a=0$.
An injective linear map on a finite-dimensional space is bounded below, and by continuity
and compactness the lower bound is uniform in $x\in I_0$. Since $\cB_{1,2}$ differs from
the boundary operator by $O(\eta_1+\eta_2)$, the lower bound persists for $\eta_0$ small.

\emph{Trace identity.}  $M^{(A)}_{1,2}$ satisfies
$M_1^{-1}M^{(A)}_{1,2}M_2^{-1}-\cS[M^{(A)}_{1,2}]=A$. Multiply by $M_1-M_2$ and take the trace. By cyclicity,
$\Tr_d\bigl(M_1^{-1}M^{(A)}_{1,2}M_2^{-1}(M_1-M_2)\bigr)=\Tr_d\bigl(M^{(A)}_{1,2}(M_2^{-1}-M_1^{-1})\bigr)$, and
$M_2^{-1}-M_1^{-1}=(z_1-z_2)J+\cS[M_1-M_2]$. Using the symmetry of $\cS$,
\[
  \begin{aligned}
  \Tr_d\bigl(A(M_1-M_2)\bigr)&=(z_1-z_2)\Tr_d(M^{(A)}_{1,2}J)+\Tr_d\bigl(M^{(A)}_{1,2}\cS[M_1-M_2]\bigr)
  -\Tr_d\bigl(\cS[M^{(A)}_{1,2}](M_1-M_2)\bigr)\\
  &=(z_1-z_2)\Tr_d(JM^{(A)}_{1,2}).
  \end{aligned}
\]
For $z_1\ne z_2$, division by $z_1-z_2$ proves the identity. The case $z_1=z_2$ follows
from continuity, as  the same-half-plane stability operator is invertible by (i), and its
inverse depends analytically on the parameters.
\end{proof}

\subsection{Condition (R) holds outside a finite set}\label{sec:R}

\begin{proposition}\label{prop:R-generic}
There is a finite set $\mathcal E_R\subset\R$ such that (R) holds at every bulk energy
$E\notin\mathcal E_R$.
\end{proposition}

The proof uses properties of algebraic functions. $\det\cB_z$ is an algebraic function of $z$ and is not
identically zero, since it tends to $1$ as $z\to\ii\infty$. Its zeros and the branch
points and poles of $M$ therefore give a finite exceptional set. The limit of
$\det\cB_z$ follows from the nilpotency in \cref{def:linearization}(a), which controls
the contribution of the nonzero limit of $M(z)$ at infinity.
 This uses neither noncompositeness of the polynomial nor minimality of the linearization.

\begin{proof}
\emph{Step 1: $\det\cB_z\to1$ as $z\to\ii\infty$.} We call a $(d-1)\times(d-1)$ matrix
\emph{of positive degree} if it is a linear combination of nonempty products
$(D_0^{-1}D_{r_1})\cdots(D_0^{-1}D_{r_m})$. By \cref{def:linearization}(a), every product
of $\nu$ matrices of positive degree vanishes, and a product of a matrix of positive
degree with $I+(\text{positive degree})$ is again of positive degree. Applying $\tau$ to
\eqref{eq:D-inverse-series} with $x=s$ gives
\[
  (\mathrm{id}\otimes\tau)[D(s)^{-1}]\,D_0=I+(\text{positive degree}),
\]
hence
\[
  (\mathrm{id}\otimes\tau)[D(s)^{-1}]\,D_r=\bigl((\mathrm{id}\otimes\tau)[D(s)^{-1}]\,D_0\bigr)\cdot D_0^{-1}D_r
\]
is of positive degree. Write
$K_r=\bigl(\begin{smallmatrix}\alpha_r&\beta_r^*\\\beta_r&D_r\end{smallmatrix}\bigr)$ and
let $M_\infty$ be the limit of $M(z)$ from \cref{lem:mde}(iv). Then
\[
  M_\infty K_r=\begin{pmatrix}0&0\\(\mathrm{id}\otimes\tau)[D(s)^{-1}]\,\beta_r
  &(\mathrm{id}\otimes\tau)[D(s)^{-1}]\,D_r\end{pmatrix}.
\]
A product of $\nu+1$ such matrices has lower-right block equal to a product of $\nu+1$
matrices of positive degree, hence $0$, and lower-left block equal to a product of $\nu$
matrices of positive degree times a vector, hence $0$. So all products of $\nu+1$ of
the matrices $M_\infty K_r$ vanish. Since $M_\infty$ and $K_r$ are self-adjoint,
\[
  M_\infty\cS[X]M_\infty=\sum_r(M_\infty K_r)\,X\,(M_\infty K_r)^*,
\]
and the $(\nu+1)$-th power of the map $X\mapsto M_\infty\cS[X]M_\infty$ is $0$. Hence
$\det\bigl(X\mapsto X-M_\infty\cS[X]M_\infty\bigr)=1$, and by \cref{lem:mde}(iv),
$\det\cB_z\to1$ as $z\to\ii\infty$, with $\|\cB_z^{-1}\|$ bounded for large $|z|$.

\emph{Step 2: $M$ is algebraic.} Consider the polynomial map
$\mathcal F(z,T):=(K_0-zJ-\cS[T])T-I$ on $\C\times M_d(\C)$. We have $\mathcal F(z,M(z))=0$,
and its derivative in $T$ at $(z,M(z))$ is $Y\mapsto M(z)^{-1}\cB_z[Y]$, which is invertible at some
$z_0$ with large imaginary part by Step 1. So near $(z_0,M(z_0))$ the variety
$\{\mathcal F=0\}$ is a smooth curve, namely the graph of $M$. Let $\mathcal V$ be the
irreducible component containing it. It is an irreducible algebraic curve on which $z$
is nonconstant, so its function field is a finite extension of $\C(z)$. Hence every
entry $M_{ab}$ satisfies a polynomial equation $P_{ab}(z,M_{ab}(z))=0$ near
$z_0$, hence on all of $\C_+$ by analyticity. Choose $P_{ab}\in\C[z,T]$ to be the
primitive irreducible polynomial obtained by clearing denominators in the minimal
polynomial of $M_{ab}$ over $\C(z)$. The determinant $\det\cB_z$ is a polynomial
in the entries of $M(z)$, so it is also algebraic; choose its primitive irreducible
polynomial $P_{\det}(z,T)$ in the same way.

\emph{Step 3: the exceptional set.} In characteristic zero these minimal polynomials
are separable over $\C(z)$. Their leading coefficients and discriminants with respect
to $T$ are therefore nonzero polynomials in $z$; the discriminant of a polynomial of
degree one is $1$. Moreover, $P_{\det}(z,0)$ is not identically zero, since otherwise
irreducibility would force $P_{\det}$ to be a nonzero constant multiple of $T$,
contradicting $\det\cB_z\to1$. Let $Z\subset\C$ be the finite set of zeros of these
leading coefficients and discriminants, together with those of $P_{\det}(z,0)$.
Every zero of $\det\cB_z$ on $\C_+$ lies in $Z$. Put
$\mathcal E_R:=\{\Re\zeta:\zeta\in Z\}$. In particular, this set contains the real
parts of all possible zeros of $\det\cB_z$ in the interior of $\C_+$.

Let $E\notin\mathcal E_R$ be a bulk energy, and choose a bounded interval $I\ni E$ such that
the closed strip $\{\Re z\in\bar I\}$ avoids $Z$. On a slightly wider open strip, the
algebraic branches continue analytically and without poles: their leading
coefficients and discriminants do not vanish, and the strip is simply connected.
The branches agreeing with $M$ in the upper half plane thus extend through the real
axis. Their stability determinant remains nonzero, since its continued polynomial
relation and $P_{\det}(z,0)\ne0$ exclude a zero.
So $M$ and $\cB_z^{-1}$ are bounded on
$\{\Re z\in\bar I,\ 0\le\Im z\le Y\}$ for every $Y$, and for large $\Im z$ by Step 1.
Finally $\|M^{-1}\|\le\|K_0-zJ\|+\|\cS[M]\|\le C(1+|z|)$ by \eqref{eq:mde}.
\end{proof}

\begingroup\color{ForestGreen}
\subsection{Condition (S) holds outside a finite set}\label{sec:S}


In this section, we prove that the condition (S) holds outside a finite set. The main difficulty is to prove that,  when the polynomial $p$ is noncomposite and the linearization we take
is minimal, we have 
\begin{align}
  \dim \ker\cB_{E+i0,E-i0}= 1 
\end{align}
holds for all but finitely many energies $E$.

In order to show the kernel of $\cB_{E+i0,E-i0}$ has only one dimension,
we will use the Perron-Frobenius theory for the irreducible positive operators \cite{EH}.
Let 
\begin{equation}
  \Phi[\cdot]= M_+\cS[\cdot]M_-=\sum_{r\geq 1}M_+K_r(\cdot)K_rM_-,
\end{equation} Then $\cB_{E+i0,E-i0}= 1-\Phi$,
the positivity of $\Phi$ follows from the positivity of $\cS$ and $M_-^*=M_+$, and the 
irreducibility will follow from the irreducibility of $\{M_+ K_r\}_{r\geq 1}$. As we know $\Phi[Q]=Q$, and in our case
$Q>0$ which we will show later, Perron-Frobenius theory implies that $1$ must be the 
spectral radius of $\Phi$ and must be a simple eigenvalue. Then the dimension one of 
$\ker \cB_{E+i0,E-i0}$ concludes.

So the problem becomes how to show the irreducibility of $\{M_+K_r\}_{r\geq 1}$. The 
following lemma says that it's sufficient to prove that $\{(K_0-EJ)^{-1}K_r\}_{r\geq 1}$ is
irreducible.

\begin{lemma}\label{lem:irreucible to (S)}
  Let $E$ be a bulk energy satisfying the condition (R), with $E\neq p(0)$.
  Assume that $\{(K_0-EJ)^{-1}K_r\}_{r\geq 1}$ is irreducible. Then we have $Q_E=\Im M_+(E)>0$
  and $\{M_+(E)K_r\}_{r\geq 1}$ is irreducible.
  Furthermore, condition (S) holds.
\end{lemma}

\begin{proof}[Proof of \cref{lem:irreucible to (S)}]
  Let $\mathcal{W}$ be a common invariant subspace of $\{M_+K_r\}_{r\geq 1}$, then we have $K_r\mathcal{W}\subset M_+^{-1}\mathcal{W}$, and thus $K_rM_+K_r \mathcal{W}\subset K_r\mathcal{W}\subset M_+^{-1}\mathcal{W}$. Recall the matrix Dyson equation saying that $K_0-EJ=M_+^{-1}+\sum_{r\geq 1 }K_rM_+K_r$, we have $(K_0-EJ)\mathcal{W}\subset M_+^{-1}\mathcal{W}$. As both $K_0-EJ$ and $M_+$ are invertible matrices,  the two image spaces above have the same dimension as $\dim \mathcal{W}$ and are equal to each other, thus $\mathcal{W}=(K_0-EJ)^{-1}M_+^{-1}\mathcal{W}$. Then we have 
  $(K_0-EJ)^{-1}K_r\mathcal{W}\subset (K_0-EJ)^{-1}M_+^{-1}\mathcal{W}=\mathcal{W}$. So $\mathcal{W}$ is a common invariant subspace of $\{(K_0-EJ)^{-1}K_r\}_{r\geq 1}$, so it has to be $0$ or $\mathbb{C}^d$. So $\{M_+K_r\}_{r\geq 1}$ are irreducible.

  The positivity of $Q$ then follows from the irreducibility of $\{M_+K_r\}_{r\geq 1}$. As $Q=M_+\cS[Q]M_-=\sum_r M_+K_rQ(M_+K_r)^*$, for any $v\in \ker Q$, we have $0=v^*Qv=\sum_r\|Q^{\frac{1}{2}}(M_+K_r)^*v\|^2$, so $\ker Q$ is a common invariant subspace of all $(M_+K_r)^*$. As  $(M_+K_r)^*\ker Q\subset\ker Q$ is equivalent to $(M_+K_r)(\ker Q)^\perp\subset (\ker Q)^\perp$, and the self-adjointness of $Q$ gives  $(\ker Q)^\perp=\ran Q$. So $\ran Q$ is a common invariant subspace of $\{M_+K_r\}_{r\geq 1}$, thus it has to be $0$ or $\mathbb C^d$. As $Q_{11}=q_E>0$ due to the bulk assumption, $\ran Q=\mathbb C^d$. So $Q>0$. Also, $\Tr_d C_E=\sum_r \Tr_d K_r QK_rQ=\sum_r\|Q^{\frac{1}{2}}K_rQ^{\frac{1}{2}}\|_{\text{HS}}^2>0$. Here we used there is at least some $K_r\neq 0$, otherwise the polynomial is a constant.

  Now we know $\Phi$ is an irreducible positive operator on $M_d(\mathbb C)$ and $Q>0$ is a positive eigenvector of $\Phi$ with eigenvalue $1$. Then Perron-Frobenius theory \cite{EH} gives that $1$ must be a simple eigenvalue, that is $\dim \ker \mathcal{B}_{E+i0,E-i0}=1$. \textcolor{red}{ Therefore, $ \ker \mathcal{B}_{E+i0,E-i0}$  is the one dimensional subspace generated by $Q$. The same proof applies to $\ker \mathcal{B}_{E-i0,E+i0}$ . Therefore}
   (S) holds.

\end{proof}

Now the main difficulty becomes to prove the irreducibility of $\{(K_0-EJ)^{-1}K_r\}_{r\geq 1}$ for all but finitely many $E$. We first introduce the following determinant identity which connects the polynomial $p$ with $\{(K_0-EJ)^{-1}K_r\}_{r\geq 1}$.

\begin{lemma}[Determinant identity]\label{lem:det-identity}
Let $E\neq p(0)$. Then for every
$n\in\N$ and every $X\in M_n(\C)^k$,
\[
  \det\Bigl(I_{dn}-\sum_{r=1}^k(K_0-EJ)^{-1}K_r\otimes X_r\Bigr)=\det \left(\frac{p(X)-E}{p(0)-E}\right).
\]
In particular, the two determinants above are equal as polynomials of the matrix entries.
\end{lemma}
\begin{proof}[Proof of \cref{lem:det-identity}]

Recall the definition of the linearization gives us that
\begin{equation}L=
    \begin{pmatrix}
        a & b^*\\
        b & D
    \end{pmatrix}=K_0 -\sum_{r=1}^k K_r x_r
\end{equation}
where $D^{-1}$ is polynomial and $p=a-b^*D^{-1}b$. Now evaluate these at $x=X$ and \textcolor{red}{ apply the Schur determinant formula}, we have
\begin{equation}
   \det( L(X)-EJ\otimes I_n)=\textcolor{red}{ \det D(X)}\det(p(X)-E),
\end{equation}

We have $D(X)=D_0\otimes I_n (I_{(d-1)n}-\sum_{r\geq 1}(D_0^{-1}D_r)\otimes X_r)$. As we have shown that every product of $\nu$ matrices within $\{(D_0^{-1}D_r)\}$ \textcolor{red}{  vanishes} when $\nu$ is large enough by \cref{def:linearization}(a) and \eqref{eq:D-inverse-series}, the  matrix $\sum_r (D_0^{-1}D_r)\otimes X_r$ is nilpotent. So  it has a Jordan form with all zeros on the diagonal, and hence $\det(I_{(d-1)n}-\sum_{r=1}^k(D_0^{-1}D_r)\otimes X_r)=1$. Then $\det D(X)=\det(D_0\otimes I_n)=\det(D_0)^n$. Recall that $\det(K_0-EJ)=\det D_0\cdot(p(0)-E)$ by \eqref{eq:detK}, then we have

\begin{equation}
    \det\Bigl(I_{dn}-\sum_{r=1}^k(K_0-EJ)^{-1}K_r\otimes X_r\Bigr)=
    \frac{\det(D_0)^n\det (p(X)-E)}{\det(D_0)^n(p(0)-E)^n}=\det\left(\frac{p(X)-E}{p(0)-E}\right).
\end{equation}
\textcolor{red}{Furthermore,} the two polynomials that agree on $M_n(\mathbb C)^k\cong\C^{kn^2}$ are equal.
    
\end{proof}

Before we continue the proof, we need to introduce several algebraic inputs as  \textcolor{red}{ follows}.

\begin{theorem}[Algebraic inputs]\label{thm:algebraic-inputs}
\begin{enumerate}[label=(\alph*)]
  \item (Free Bertini theorem \cite[Thm.~3.2]{V}) If $p$ is noncomposite, then $p-E$
  is irreducible for all but finitely many $E\in\C$.
  \item (\cite[Theorem~4.3(1)]{HKV}) 
  For $n\in\N$ let $\Omega^{(n)}=(\Omega^{(n)}_1,\dots,\Omega^{(n)}_k)$ be a
tuple of \emph{generic} $n\times n$ matrices, i.e.\ their $kn^2$ entries are independent
commuting variables.
  Let $f\in\C\langle x_1,\dots,x_k\rangle$ be
  irreducible with $f(0)=1$. Then there is $n_0\in\N$ such that $\det f(\Omega^{(n)})$
  is an irreducible polynomial for all $n\ge n_0$.
  \item (\cite[Corollary~3.4]{KV}) Let
  $B_1,\dots,B_k\in M_m(\C)$. If $\det\bigl(I_{mn}-\sum_rB_r\otimes X_r\bigr)\neq0$ for
  all $n\in\N$ and all $X\in M_n(\C)^k$, then $(B_r)_r$ is jointly nilpotent.
\end{enumerate}
\end{theorem}
Here the free Bertini theorem \textcolor{red}{ allows us to restrict to} the case where $p-E$ is irreducible. And with the other inputs, we are ready to prove the irreducibility of $\{(K_0-EJ)^{-1}K_r\}_{r=1}^k$.

\begin{proposition}[Irreducibility of the normalized pencil]\label{prop:irreducible-pencil}
Assume the linearization is minimal, $E\in\R$, $E\ne p(0)$, and $p-E$ is irreducible. Then the
tuple $\bigl((K_0-EJ)^{-1}K_r\bigr)_{r=1}^k$ is irreducible.
\end{proposition}

\begin{proof}[Proof of \cref{prop:irreducible-pencil}]
    Here we let $A_r:=(K_0-EJ)^{-1}K_r$ for $1\leq r\leq k$ and let $f=\frac{p-E}{p(0)-E}$. Assuming that $\{A_r\}_r$ is reducible, we will do a proof by contradiction.

     We can take a maximal chain $0=V_0\subsetneq V_1\subsetneq\dots\subsetneq V_t=\C^d$ of increasing common invariant subspaces of $\{ A_r\}_r$. The reducibility of  $\{ A_r\}_r$ makes $t\geq 2$. Take a basis of $\C^d$ adapted to this chain, that is, we first take a basis of $V_1$, and then extend it to a basis of $V_2$, and then extend to further higher subspaces until it becomes a basis of $V_t=\C^d$. Under such a basis, every $A_r$ is a block upper triangular matrix with diagonal blocks as $\{A^{(i)}_r\}_{i=1}^t$. The maximality of the chain implies that $\{A^{(i)}_r\}_{r=1}^k$ is irreducible for every $i$.

     Now for $X\in M_n(\C)^k$, $I-\sum_r A_r\otimes X_r$ is a block upper triangular matrix with diagonal blocks $\{I-\sum_r A^{(i)}_r\otimes X_r\}_{i=1}^t$. Due to \cref{lem:det-identity}, for every $n\in\N$, we can write the determinant of $f(X)$ as
\begin{equation}\label{eq:det-factorization}
  \det (f(X))=\prod_{i=1}^t\Delta^{(n)}_i(X),\qquad
  \Delta^{(n)}_i(X):=\det\Bigl(I-\sum_rA^{(i)}_r\otimes X_r\Bigr).
\end{equation}
By \cref{thm:algebraic-inputs}(b), there is a large $n_0$ such that for every $n\geq n_0$, $\det f(X)$ is an irreducible polynomial over the matrix entries. Hence there is only one nonconstant $\Delta_i^{(n)}$.  For every $n\in \N$, let $\mathcal{C}_n$ be the set of indices $i$ where $\Delta_i^{(n)}$ is constant. For $n\geq n_0$, we have $|\mathcal{C}_n|=t-1$. It can be observed that $\{\mathcal{C}_n\}$ is a decreasing sequence, i.e., $\mathcal{C}_{n_1}\supset \mathcal{C}_{n_2}$ for $n_1 \leq n_2$. So that $\mathcal{C}_n$ will eventually decrease to a set $\mathcal{C}$ with $|\mathcal{C}| = t-1$ within finite steps.

Now we show that for every $i\in \mathcal{C}$ we have \textcolor{red}{$A_r^{(i)}=0$ for every $r$}. As $\det\bigl(I-\sum_rA^{(i)}_r\otimes X_r\bigr)=1\neq0$ for all $n$ and all $X$, \cref{thm:algebraic-inputs}(c) shows that $\{A_r^{(i)}\}_r$ is jointly nilpotent. For such jointly nilpotent family, we can always take a nontrivial common kernel vector as following, we first take a nonzero product  of the maximal length with elements in $\{A_r^{(i)}\}_r$, then take a vector from the range of the product. Hence we construct a one-dimensional common invariant subspace of $\{A_r^{(i)}\}_r$. Due to the irreducibility, they only act on this kernel and hence they are zeros.

As $|\mathcal{C}|=t-1$, we have $1\in \mathcal{C}$ or $t\in \mathcal{C}$. In either case we can construct a nontrivial common  kernel of $\{K_r\}_r$ as  \textcolor{red}{ follows: }When $1\in \mathcal{C}$, under the basis above, the first column of all $A_r$ has to be zero, so $V_1\neq 0$ is a common kernel. When $t\in \mathcal{C}$, the last row of $\{A_r\}_r$ is zero, and we can take a $u\in \C^d$ such that $u^*A_r =0$ for all $r$. Using the self adjointness, we have
$K_r(K_0-EJ)^{-1}u=0$, and $\C (K_0-EJ)^{-1}u$ is a common kernel.

Either case contradicts with \cref{lem:no-common-kernel}, which says $\bigcap_r\ker K_r=\{0\}$
\end{proof}

With all the results we have, we can conclude the proof of \cref{prop:generic}

\begin{proof}[Proof of \cref{prop:generic}]
(R) holds for all but finitely many bulk energies by \cref{prop:R-generic}. For (S),
  Free Bertini theorem \cref{thm:algebraic-inputs}(a) says $p-E$ is irreducible for all but finitely many $E$. \textcolor{red}{There is only one $E=p(0)$. Therefore,  \cref{prop:irreducible-pencil}  and \cref{lem:irreucible to (S)}  gives  (S)  for all but finitely many $E$. As a consequence, both (S) and (R) holds at all but finitely many $E$.}
\end{proof}
 
\endgroup

\section{Local laws}\label{sec:locallaws}

From now on we fix a bulk energy $E$ satisfying (R) and (S), and let $I_0\ni E$, $\eta_0$ be defined as
in \cref{lem:two-point}. We can always choose $\eta_0\le1$, \textcolor{red}{since } if $\eta_0>1$ then the stability bounds in  \cref{lem:two-point} still hold for $\eta_i\leq 1$.  Fix a small $\delta>0$ and
consider spectral parameters $(z_1,z_2)$ in the following domain
\begin{equation}\label{eq:domain}
  \Re z_1=\Re z_2=x\in I_0,\qquad N^{-1+\delta}\le|\Im z_j|\le\eta_0,
  \qquad \eta_j:=|\Im z_j|,\quad \eta:=\min(\eta_1,\eta_2).
\end{equation}
The two parameters $(z_1,z_2)$ may lie in the same or in different half planes. For deterministic matrix $A\in M_d(\C)$,
we write
\[
  R_j=R(z_j),\qquad G_j=G(z_j)=\pt{R_j},\qquad M_j=M(z_j),
\]
\[
  G^{(A)}_{1,2}:=\pt{R_1A\otimes I_NR_2},\qquad M^{(A)}_{1,2}:=\cB_{1,2}^{-1}[M_1AM_2].
\]

Here we recall that we have defined $\langle \cdot \rangle=\mathrm{id}_d\otimes \frac{1}{N} \Tr_N $

Noncompositeness of the polynomials was only used to get the stability condition (S), and the following argument will only rely on those stability conditions (R) and (S), and not directly use the noncompositeness.

\subsection{Local laws}

Here we introduce the local laws which we will prove in the following subsections.
\begin{theorem}[One-resolvent local law; \cite{EKN}]\label{thm:one-law}
Uniformly in $\Re z\in I_0$ and $N^{-1+\delta}\le|\Im z|\le1$,
\[
  \max_{i,j}\|R^{ij}(z)-\delta_{ij}M(z)\|\prec\frac1{\sqrt{N|\Im z|}},\qquad
  \|G(z)-M(z)\|\prec\frac1{N|\Im z|}.
\]
\end{theorem}

When diagonal variances $v_{r,i}=1$, this is \cite[Theorem~5.1]{EKN}, the extension to bounded $v_{r,i}$ under assumptions \eqref{ass:A} and \eqref{ass:B} can be proven with minor modifications, so we omit \textcolor{red}{ the details}. The proof of their theorem also requires nilpotent linearization and the stability bounds (M1),(M2) in their paper. For us, the nilpotency of our linearization is shown in \cref{rem:EKN-nilpotent}, and their stability bounds are covered by our condition (R). They also choose $p(0)=1$, and we can set $\Tilde{p}=p-p(0)+1$ and $\Tilde{z}=z-p(0)+1$, the results will be unchanged.

\begin{theorem}[Two-resolvent law]\label{thm:two-law}
Uniformly on \eqref{eq:domain},
\[
  \sup_{A\in M_d(\mathbb C),\|A\|\le1}\bigl\|G^{(A)}_{1,2}-M^{(A)}_{1,2}\bigr\|\prec\frac1{N\eta^2}.
\]
\end{theorem}

The following proposition shows that when the matrices we \textcolor{red}{ consider are} regular, we can gain an improvement for the bound of the expectation of the two-resolvent local laws. Such an improvement will \textcolor{red}{allow} us to prove a quantum unique ergodicity in \cref{sec:que}.

\begin{proposition}[Regular two-resolvent chains in expectation]\label{prop:regular-exp}
Let $(z_1,z_2)$ be as in \eqref{eq:domain}, and let deterministic $A,C$ be regular at $x=\Re z_j$ with
$\|A\|,\|C\|\le1$. Then for every $\xi>0$,
\[
  \Bigl|\E\Tr_d\Bigl(\bigl(G^{(A)}_{1,2}-M^{(A)}_{1,2}\bigr)C\Bigr)\Bigr|
  \le C_\xi N^\xi\Bigl(\frac1{N^2\eta^3}+\frac1{N\eta^{3/2}}+\frac1{N^{3/2}\eta^{5/2}}\Bigr).
\]
\end{proposition}

\subsection{Cumulant expansion and the covariance identities}

In this subsection we introduce the main ideas and the main tools to prove the local laws. We first recall the cumulant expansion.

For $r\in\{1,\dots,k\}$ and $i,j\in\{1,\dots,N\}$ let
\[
  \Delta_{r,ij}:=K_r\otimes E_{ij},\qquad
  \partial_{r,ij}:=\text{directional derivative in the direction }\Delta_{r,ij}\text{ of }W.
\]
Since $R=\bigl((K_0-zJ)\otimes I_N-W\bigr)^{-1}$, we have
$\partial_{r,ij}R=R\Delta_{r,ij}R$. The
second-order cumulant expansion is
\begin{equation}\label{eq:gaussian-ibp}
  \E[(X_r)_{ij}F]=\frac1N\E[\partial_{r,ji}F]+\frac{2-\beta}{\beta}\frac1N\E[\partial_{r,ij}F]
  +\delta_{ij}\frac{v_{r,i}-2/\beta}{N}\E[\partial_{r,ii}F]+(\text{cumulants of order}\ge3),
\end{equation}
{\color{ForestGreen}

The first term in the right hand side is the derivative corresponding to the complex Gaussian, and the second one is a correction term for real Gaussian, and the third one is a correction term to bounded diagonal variance. If our Wigner matrices are real or complex Gaussian, then by Gaussian integration by parts, only the first three terms appear. For more general distributions, we need to deal with the higher order cumulant terms. These higher-order terms will be dealt with in  \cref{app:cumulants}, and in this section we mainly deal with the Gaussian integration parts.

Now we introduce the second-order renormalization from \cite{CEHS24} , denoted as the underlined terms. For a function $f(W)$ of block Wigner matrices $W$, we define 
\begin{equation}
    \underline{Wf(W)}:=Wf(W)-\widetilde{\mathbb E}_{\widetilde W}[\widetilde W \partial_{\widetilde W}f(W)].
\end{equation}

Here $\widetilde W$ is a block GUE with the same block structure $\{K_r\}_{r=1}^k$ as $W$, and independent of $W$. $\partial_{\widetilde W}$ is a directional derivative in the direction of $\widetilde W$. Note that if $W$ is a block GUE then $\E [\underline{Wf(W)}]=0$, and the subtracted term is exactly the term corresponding to the complex Gaussian in the second order cumulant expansions. When $W$ is not a block GUE, we still expect these underlined terms are small fluctuations.

In particular, we have
\begin{align}
    &\WR{R_1}=WR_1-\cS[G_1]\otimes I_NR_1,\qquad\\
    &\WR{R_1A\otimes I_NR_2}:=WR_1A\otimes I_NR_2-\cS[G_1]\otimes I_N R_1A\otimes I_NR_2-\cS\bigl[G^{(A)}_{1,2}\bigr]\otimes I_NR_2 .
\end{align}

Starting from $I=R\bigl((K_0-zJ)\otimes I_N-W\bigr)$ and \textcolor{red}{regrouping} the terms into the renormalized terms above, we can get the following identities.

\begin{lemma}[Exact identities]\label{lem:defect}
\begin{align}
  \cB_{z_1}[G_1-M_1]&=M_1\cS[G_1-M_1](G_1-M_1)+M_1\pt{\WR{R_1}},\label{eq:defect-one}\\
  \cB_{1,2}\bigl[G^{(A)}_{1,2}-M^{(A)}_{1,2}\bigr]
  &=M_1A(G_2-M_2)+M_1\cS[G_1-M_1]G^{(A)}_{1,2}\notag\\
  &\quad+M_1\cS\bigl[G^{(A)}_{1,2}\bigr](G_2-M_2)+M_1\pt{\WR{R_1AR_2}}.\label{eq:defect-two}
\end{align}
\end{lemma}

In some sense, these identities can be seen as the self-consistent equations of one or two resolvents. By controlling the small fluctuations of the renormalized terms and with the help of stability bounds, we will  \textcolor{red}{ bound} $\|G_{1,2}^{(A)}-M_{1,2}^{(A)}\|$ in \cref{sec:proof of two law}.

\begin{proof}
From $\bigl((K_0-z_1J)-W\bigr)R_1=I$ we get $WR_1=(K_0-z_1J)R_1-I$. And using the matrix Dyson equation
$K_0-z_1J=M_1^{-1}+\cS[M_1]$, we have
\begin{equation}
      R_1=M_1+M_1\cS[G_1-M_1]R_1+M_1\WR{R_1}.\label{eq:one dyson}
\end{equation}
Now we take the normalized partial trace of the formula above, we will get \eqref{eq:defect-one}. 

To get \eqref{eq:defect-two}, we multiply the \eqref{eq:one dyson} by
$A\otimes I_NR_2$ on the right and \textcolor{red}{use} $\WR{R_1}A\otimes I_N R_2=\WR{R_1A\otimes I_N R_2}+\cS[G^{(A)}_{1,2}]R_2$, we get
\begin{align}
     R_1A\otimes I_NR_2 &=(M_1A)\otimes I_NR_2+(M_1\cS[G_1-M_1])\otimes I_NR_1A\otimes I_NR_2\\
     &+(M_1\cS\bigl[G^{(A)}_{1,2}\bigr])\otimes I_N R_2+M_1\otimes I_N\WR{R_1AR_2}.
\end{align}
Take the normalized partial trace again, and using $\cB_{1,2}[M^{(A)}_{1,2}]=M_1AM_2$, we get \eqref{eq:defect-two}.
\end{proof}

}

Below is the a priori bounds we will use later.

\begin{lemma}[A priori bounds]\label{lem:apriori}
Let $\Omega$ be the event where $\max_r\|X_r\|\le C_0$ and
$\max_{i,j}\|R^{ij}(z_j)\|+\|G_j\|\le C$ for $j=1,2$. Then $\Omega$ holds with
overwhelming probability. And on the event $\Omega$, for all $A,B\in M_d(\C)$ with $\|A\|,\|B\|\le1$, we have the following bounds
\begin{enumerate}[label=(\roman*)]
  \item $\|R_j\|\le C/\eta_j$, $\|R_j\|_\HS^2\le CN/\eta_j$, and for every $i$,
  $\sum_k\|R_j^{ik}\|_\HS^2+\sum_k\|R_j^{ki}\|_\HS^2\le C/\eta_j$;
  \item $\|(R_1A\otimes I_NR_2)^{ij}\|\le C/\sqrt{\eta_1\eta_2}$,
  $\|R_1A\otimes I_NR_2\|_\HS\le C\sqrt N\,\eta^{-3/2}$, and
  $\|G^{(A)}_{1,2}\|\le C/\sqrt{\eta_1\eta_2}\le C/\eta$;
  \item $\|(R_1A\otimes I_NR_2B\otimes I_NR_3)^{ij}\|\le C\eta^{-2}$ for $R_3\in\{R_1,R_2\}$.
\end{enumerate}
\end{lemma}

\begin{proof}
$\max_r\|X_r\|\le C_0$ holds with overwhelming probability because of the spectral norm bound of Wigner matrices, and $\max_{i,j}\|R^{ij}(z_j)\|+\|G_j\|\le C$ holds with overwhelming probability following from 
\cref{thm:one-law} and $\|M\|\le C$.

For (i), in the first bound we use $\|R\|\le\|R_\infty\|+\|V\|^2\|(H_N-z)^{-1}\|$. And others follows from the Ward's identity \cref{lem:schur}(vi), we have
\[
  \sum_k\|R^{ik}\|_\HS^2=\Tr_d\bigl((RR^*)^{ii}\bigr)\le Cd+\frac C\eta\,|\Tr_d(\Im R^{ii})|\le\frac C\eta,
\]
and similarly for columns with $R^*R$. Then summing over $i$ gives the bound of $\|R_j\|_\HS^2$.
For (ii), using Cauchy--Schwarz inequality, we have
\[
  \|(R_1A\otimes I_NR_2)^{ij}\|\le\Bigl(\sum_k\|R_1^{ik}\|^2\Bigr)^{1/2}\Bigl(\sum_k\|R_2^{kj}\|^2\Bigr)^{1/2};
\]
This gives the bound $\frac{C}{\sqrt{\eta_1\eta_2}}$ from (i).
Then we take an average over $i=j$ in the above formula to get the bound for $G^{(A)}_{1,2}=\frac{1}{N}\sum_{i=1}^N(R_1A\otimes I_NR_2)^{ii}$. For the bound of $\|R_1A\otimes I_NR_2\|_\HS$, we use $\|R_1A\otimes I_NR_2\|_\HS\le\|R_1\|\|A\|\|R_2\|_\HS$.

For (iii), as similar in (ii), using Ward's identity and $\|R_j\|\leq \frac{C}{\eta_j}$ we get
\[
  \sum_k\|(R_1AR_2)^{ik}\|_\HS^2=\Tr_d\bigl((R_1AR_2R_2^*A^*R_1^*)^{ii}\bigr)
  \le\|R_2\|^2\,\Tr_d\bigl((R_1R_1^*)^{ii}\bigr)\le C\eta^{-3}. 
\] 
Then using the Cauchy--Schwarz inequality  we get the desired bound.
\qedhere

\end{proof}

We also record the following identities for the convenience of  \textcolor{red}{calculating} the derivatives.

\begin{lemma}[Covariance identities]\label{lem:covariance}
For $Z,Z_1,Z_2\in M_d(\C)\otimes M_N(\C)$:
\begin{align}
  \frac1N\sum_{r,i,j}\Delta_{r,ij}\,Z\,\Delta_{r,ji}&=\cS\bigl[\pt{Z}\bigr],\label{eq:cov-main}\\
  \frac1N\sum_{r,i,j}\Delta_{r,ij}\,Z\,\Delta_{r,ij}&=\frac1N\sum_rK_rZ^\Gamma K_r,\label{eq:cov-transpose}\\
  \ntr\bigl(\Delta_{r,ij}Z\bigr)&=\frac1N\Tr_d\bigl(K_rZ^{ji}\bigr).\label{eq:cov-bilinear}
\end{align}
Consequently
\[
  \begin{aligned}
  \Bigl|\frac1N\sum_{r,i,j}\ntr(\Delta_{r,ij}Z_1)\,\ntr(\Delta_{r,ji}Z_2)\Bigr|
  &=\Bigl|\frac1{N^3}\sum_r\sum_{i,j}\Tr_d(K_rZ_1^{ji})\Tr_d(K_rZ_2^{ij})\Bigr|\\
  &\le\frac{C}{N^3}\|Z_1\|_\HS\|Z_2\|_\HS,
  \end{aligned}
\]
and the same bound holds with $\Delta_{r,ij}$ in place of $\Delta_{r,ji}$.
\end{lemma}

\begin{proof}
First observe that $(K_r\otimes E_{ij})Z(K_r\otimes E_{ji})=K_rZ^{jj}K_r\otimes E_{ii}$, then by summing over
$i,j$ this turns out to be $NK_r\pt{Z}K_r\otimes I_N$. Similarly we also have
$(K_r\otimes E_{ij})Z(K_r\otimes E_{ij})=K_rZ^{ji}K_r\otimes E_{ij}$, and 
$\Tr_{dN}((K_r\otimes E_{ij})Z)=\Tr_d(K_rZ^{ji})$. The bound \eqref{eq:cov-bilinear} follows from Cauchy--Schwarz inequality
over the indices $(i,j)$ and $|\Tr_d(K_rZ^{ji})|\le C\|Z^{ji}\|_\HS$.
\end{proof}

\subsection{Proof of the two-resolvent law}\label{sec:proof of two law}

{\color{ForestGreen}
Now we come to the proof of \cref{thm:two-law}. As in the self-consistent equation in \cref{lem:defect}, we can represent $\cB_{1,2}\bigl[G^{(A)}_{1,2}-M^{(A)}_{1,2}\bigr]$  with the error of one-resolvent local laws and the small fluctuations from the renormalized terms. To control the renormalized terms, we estimate its $2p$-th moments with cumulant expansions, as in \cref{lem:fluct-moments} below. Finally, to solve the $\|G^{(A)}_{1,2}-M^{(A)}_{1,2}\|$ from the equation, we need to get use of the boundedness of the inverse of $\cB_{1,2}$, with the help of \cref{lem:two-point}(iv) when $z_1,z_2$ are in the  different sides of complex half planes.

Below we prove the bounds for the renormalized terms. To lower down the length of formulas, sometimes we omit the $\otimes I_N$ notation for the matrices like $A\otimes I_N$ with $A\in M_d(\C)$ by abuse of notation . The exact meaning can be determined from the context.}

\begin{lemma}[Moments of the fluctuation term]\label{lem:fluct-moments}
For deterministic $A,C\in M_d(\C)$ with $\|A\|,\|C\|\le1$ and every $p\in\N$,
\[
  \E\Bigl|\Zq\Bigr|^{2p}\le C_p\Bigl(\frac1{N\eta^2}\Bigr)^{2p},
\]
uniformly on \eqref{eq:domain}. 
\end{lemma}

\begin{proof}

We compute the $2p-$th moments as
\begin{align}
     \E\Bigl|\Zq\Bigr|^{2p}&=\E[(\Zq)\\
     &\times(\Zq)^{p-1}\overline{(\Zq)^p}],
\end{align}

and in order to apply the cumulant expansion, we expand the first term in the right hand side as 
\begin{align}
  \sum_{r,i,j}(X_r)_{ij}\,\ntr\bigl(M_1\Delta_{r,ij}R_1AR_2C\bigr)
  -\Tr_d(M_1\cS[G_1]G^{(A)}_{1,2}C+M_1\cS\bigl[G^{(A)}_{1,2}\bigr]G_2C).
\end{align}

Then we do the integration by parts with respect to the $(X_r)_{ij}$ in the first terms, and the derivatives will hit on the first, second and the third terms respectively. Now we estimate these derivatives. We will do the estimates on the event $\Omega$, where the bounds for the resolvents in \cref{lem:apriori} hold. The contribution from the complement of $\Omega$ is $O(N^{-D})$ for some large $D$, because every quantity \textcolor{red}{ involved has   bounded moments }.

We first consider the derivative hits on $\ntr(M_1\Delta_{r,ij}R_1AR_2C)$ in the first term. In the block GUE case,  the derivative will cancel with the subtracted terms exactly,
by the definition of renormalized terms. In other cases, there will be additional correction for the real symmetric case and bounded diagonal variance, which we estimate as following.

\emph{(a) Real symmetric term ($\beta=1$), same derivative.} By \eqref{eq:cov-transpose},
\[
  \begin{aligned}
  &\frac1N\sum_{r,i,j}\partial_{r,ij}\ntr\bigl(M_1\Delta_{r,ij}R_1AR_2C\bigr)\\
  &\qquad=\frac1{N^2}\sum_r\Bigl[\Tr_{dN}\bigl(M_1K_rR_1^\Gamma K_rR_1AR_2C\bigr)
  +\Tr_{dN}\bigl(M_1K_r(R_1AR_2)^\Gamma K_rR_2C\bigr)\Bigr].
  \end{aligned}
\]
Since $\Gamma$ preserves the HS norm, by \cref{lem:apriori} this is at most
$\frac C{N^2}\|R_1\|_\HS\|R_1AR_2\|_\HS+\frac C{N^2}\|R_1AR_2\|_\HS\|R_2\|_\HS
\le\frac C{N^2}\sqrt{N/\eta}\,\sqrt N\eta^{-3/2}=\frac{C}{N\eta^2}$. So this term contributes
at most $\frac{C}{N\eta^2}\E|\Zq|^{2p-1}$. Then using Young's inequality we can bounded it as $O((\frac{1}{N\eta^2})^{2p})+\eps\E|\Zq|^{2p} $ for a small $\eps$.

\emph{(b) Diagonal variances.} The last term in \eqref{eq:gaussian-ibp} is nonzero only when
$i=j$, so there are only $N$ such terms. By
\eqref{eq:cov-bilinear} each $\partial_{r,ii}\ntr(M_1\Delta_{r,ii}R_1AR_2C)$ is $\frac1N$
times a product of a block of $R_j$ and a block of a two-resolvent chain, so the bound of the derivative is 
$N\cdot \frac{1}{N}\cdot \frac{1}{N}\cdot O(1)\cdot O(\frac1{\eta})=O(\frac{1}{N\eta})$, which is smaller than $O(\frac{1}{N\eta^2})$. Then applying the Young's inequality again, we get $O((\frac{1}{N\eta})^{2p})$

Now we estimate the derivatives on the $p-1$ and $p$-th power terms.

\emph{(c) Gaussian terms, derivative on the powers.} When $\partial_{r,ji}$ hits one of the
remaining factors, we get at most $2p-1$ terms, each one takes the form
\[
  \frac1N\sum_{r,i,j}\ntr\bigl(M_1\Delta_{r,ij}R_1AR_2C\bigr)\,
  \partial_{r,ji}\Zq
\]
or its conjugate, and then times a product of remaining $2p-2$ factors.
To compute the derivative with respect to the renormalized terms, we first represent these renormalized terms with resolvents. We eliminate $W$ by using $WR_1=(K_0-z_1J)R_1-I$, then we get 
\begin{equation}\label{eq:Z-without-W}
  \begin{aligned}
  \Zq={}&\ntr\bigl(M_1(K_0-z_1J-\cS[G_1])R_1AR_2C\bigr)\\
  &-\ntr(M_1AR_2C)-\ntr\bigl(M_1\cS[G^{(A)}_{1,2}]R_2C\bigr).
  \end{aligned}
\end{equation}
Then a derivative either hits a resolvent directly, or hits on a resolvent inside the
$\cS$; in the latter case we move $\cS$ to the other factor using
the self-adjointness of $\cS$. In all cases
$\partial_{r,ji}\Zq=\ntr(\Delta_{r,ji}Z_2)$, where $Z_2$ is a sum of three-resolvent chains
with bounded coefficients and two-resolvent chains with a coefficient of norm $O(\eta^{-1})$
(such as $\cS[G^{(A)}_{1,2}]$ or $\cS[\pt{R_1AR_2CM_1}]$). From \cref{lem:apriori}, we have
$\|Z_2\|_\HS\le C\sqrt N\eta^{-5/2}$. By \cref{lem:covariance} with
$Z_1=R_1AR_2CM_1$, we get the bound
\[
  \begin{aligned}
  \Bigl|\frac1N\sum_{r,i,j}\ntr\bigl(\Delta_{r,ij}R_1AR_2CM_1\bigr)\,\ntr(\Delta_{r,ji}Z_2)\Bigr|
  &\le\frac C{N^3}\|R_1AR_2\|_\HS\|Z_2\|_\HS\\
  &\le\frac{C}{N^3}\cdot\sqrt N\eta^{-3/2}\cdot\sqrt N\eta^{-5/2}=C\Bigl(\frac1{N\eta^2}\Bigr)^2 .
  \end{aligned}
\]
The estimation of the real symmetric terms and the derivatives of the conjugate terms can be done in the same
way. When the diagonal-variance correction differentiates a remaining factor, write
$P_{r,ii}:=\ntr(M_1\Delta_{r,ii}R_1AR_2C)$. The bounds $|P_{r,ii}|\le C/(N\eta)$ and
$|\partial_{r,ii}\Zq|\le C/(N\eta^2)$ give
\[
  \frac CN\sum_{r,i}|P_{r,ii}|\,|\partial_{r,ii}\Zq|
  \le\frac{C}{N^2\eta^3}\le C(N\eta^2)^{-2}.
\]
Thus these terms contribute at most $C_p(N\eta^2)^{-2}\E|\Zq|^{2p-2}$. Now apply the Young's inequality again we get the $O(\frac{1}{N\eta^2})$ bound.

\emph{(d) Higher cumulants.} By \cref{prop:app-cumulants}, the cumulant terms with order large or equal to $3$
are bounded by
\[
  C_p\sum_{s=0}^{2p-1}\Bigl(\frac1{N\eta^2}\Bigr)^{s+1}\E\Bigl|\Zq\Bigr|^{2p-1-s}+O(N^{-D}).
\]
Overall, we get the $O(\frac{1}{N\eta^2})$ bound.
\end{proof}

\begin{proof}[Proof of \cref{thm:two-law}]
Fix $(z_1,z_2)$ in the \eqref{eq:domain} and $A\in M_d(\C)$. Applying \cref{lem:fluct-moments} with $C$ running over $M_d(\C)$ with $\|C\|=1$ and then applying Markov's inequality, we have $\|M_1\pt{\WR{R_1AR_2}}\|\prec\frac1{N\eta^2}$. Also, the one-resolvent local law \cref{thm:one-law} gives 
$\|M_1A(G_2-M_2)\|\prec\frac1{N\eta}$, and using $\|G_{1,2}^{(A)}\|=O(\frac{1}{\eta})$ from \cref{lem:apriori} we get
$\|M_1\cS[G_1-M_1]G^{(A)}_{1,2}\|+\|M_1\cS[G^{(A)}_{1,2}](G_2-M_2)\|\prec\frac1{N\eta}\cdot\frac1\eta$.
Hence
\begin{equation}\label{eq:BX-bound}
  \bigl\|\cB_{1,2}\bigl[G^{(A)}_{1,2}-M^{(A)}_{1,2}\bigr]\bigr\|\prec\frac1{N\eta^2}.
\end{equation}

Now we take the inverse of $\cB_{1,2}$. When both the $z_1,z_2$ is in the same complex half plane, we have $\|\cB_{1,2}^{-1}\|\le C$ as in \cref{lem:two-point}(i).

When $z_1,z_2$ are in the different half planes, $\cB_{1,2}^{-1}$ can be as large as
$(\eta_1+\eta_2)^{-1}$, so we need to control the one bad direction separately, through the inner product
against $J$. By the resolvent identity 
$R_2JR_1=\frac{R_1-R_2}{z_1-z_2}$ in \cref{lem:schur}(iv), we have
\[
  \Tr_d\bigl(JG^{(A)}_{1,2}\bigr)=\ntr(JR_1AR_2)=\ntr(AR_2JR_1)
  =\Tr_d\Bigl(A\,\frac{G_1-G_2}{z_1-z_2}\Bigr).
\]

This transform also holds for the deterministic resolvent $M_{1,2}^{(A)}$ as in \cref{lem:two-point}(v).
Subtracting the deterministic part, we have
\[
  \begin{aligned}
  \Bigl|\Tr_d\Bigl(J\bigl(G^{(A)}_{1,2}-M^{(A)}_{1,2}\bigr)\Bigr)\Bigr|
  &=\Bigl|\Tr_d\Bigl(A\,\frac{(G_1-M_1)-(G_2-M_2)}{z_1-z_2}\Bigr)\Bigr|\\
  &\prec\frac{(N\eta_1)^{-1}+(N\eta_2)^{-1}}{\eta_1+\eta_2}=\frac1{N\eta_1\eta_2}\le\frac1{N\eta^2}.
  \end{aligned}
\]

That is, the two resolvent law along the $J$ direction follows from the one resolvent law. 
Now \cref{lem:two-point}(iv) and \eqref{eq:BX-bound} give
$\|G^{(A)}_{1,2}-M^{(A)}_{1,2}\|\prec\frac1{N\eta^2}$.

\emph{Uniformity.} The bound is linear in $A$, so taking the supremum over $\|A\|\le1$ costs a
constant. Uniformity in $(z_1,z_2)$ follows from a union bound over a grid with
$N^{-10}$ spacing (the moment bounds of \cref{lem:fluct-moments} hold for every $p$, so
each grid point fails with probability $O(N^{-D}$)). The bound
$\|\partial_zR\|\le C|\Im z|^{-2}$ gives a Lipschitz constant $C\eta^{-3}$ for
$G^{(A)}_{1,2}$ on $\Omega$. Differentiating
$\cB_{1,2}^{-1}[M_1AM_2]$, using (R) and \cref{lem:two-point}(i)--(ii), gives a
Lipschitz constant $C\eta^{-2}$ for $M^{(A)}_{1,2}$. Since $\eta\ge N^{-1}$, the grid
error is $O(N^{-7})$, smaller than the target error $1/(N\eta^2)$.
\end{proof}

\subsection{Expectation bound for regular observables}

In this subsection we prove \cref{prop:regular-exp}, that is, the expectation of the two-resolvent law has a better bound than the two-resolvent law itself.

The improvement over \cref{thm:two-law} comes from two observations:
\begin{enumerate}
  \item regularity of $A$ and $C$ lets us invert $\cB_{1,2}$ with a bounded inverse, even when $z_1,z_2$ are in the 
  different complex half planes. This is \cref{lem:two-point}(iii),
  \item in expectation, the leading Gaussian terms in the cumulant expansion cancels exactly, and we don't need to take the derivative to the $p-th$ moments, which would have given a $O(\frac{1}{N\eta^2})$ error. What remains is
  the real symmetric correction terms and higher cumulants terms. The higher cumulants terms are relatively small, and the real symmetric correction can be estimated with a better Hilbert--Schmidt bound for regular chains,
  as in \cref{lem:regular-HS} below.
\end{enumerate}

\begin{lemma}[HS norm of a regular chain]\label{lem:regular-HS}
If $A$ is regular at $x$ and $\|A\|\le1$, then
\[
  \ntr\bigl(R_1AR_2(R_1AR_2)^*\bigr)\prec\frac1{\eta^2}\Bigl(1+\frac1{N\eta^2}\Bigr).
\]
\end{lemma}

\begin{proof}
We use the Ward type inequality of \cref{lem:schur}(vi). Assume first that both
$\Im z_1,\Im z_2>0$. When $\Im z_j<0$, replace $\Im R_j$ with $-\Im R_j$ in the proof.
Applying the Ward type inequality first to $R_2R_2^*$ and then to $R_1^*R_1$, and using
positivity of matrices at each step, gives
\begin{align*}
  \ntr(R_1AR_2R_2^*A^*R_1^*)
  &\le C\,\ntr(R_1AA^*R_1^*)+\frac C{\eta_2}\ntr\bigl(A\Im R_2A^*\,R_1^*R_1\bigr)\\
  &\le\frac C{\eta_1}+\frac C{\eta_2}\ntr(A\Im R_2A^*)+\frac{C}{\eta_1\eta_2}\ntr(\Im R_1\,A\,\Im R_2\,A^*).
\end{align*}
On $\Omega$, $\ntr(A\Im R_2A^*)\le\Tr_d(\Im G_2)\le C$. And the last trace in the formula above is a combination of the four
terms $\Tr_d\bigl(\pt{R(\zeta_1)AR(\zeta_2)}A^*\bigr)$ with $\zeta_j\in\{z_j,\bar z_j\}$.
Since $A$ is regular, the corresponding deterministic matrices
$\cB_{\zeta_1,\zeta_2}^{-1}[M(\zeta_1)AM(\zeta_2)]$ are bounded for all four terms, and \cref{thm:two-law} gives
$\ntr(\Im R_1\,A\,\Im R_2\,A^*)\prec1+\frac1{N\eta^2}$. Since $\eta\le1$, the claim follows.
\end{proof}

\begin{proof}[Proof of \cref{prop:regular-exp}]
We test against the transposed inverse of the stability operator. Let
\[
  \widetilde C:=(\cB_{1,2}^t)^{-1}[C],
\]
then we have $\|\widetilde C\|\le C$ by \cref{lem:two-point}(iii)and regularity of $C$. We also have
$\|M^{(A)}_{1,2}\|\le C$ by the regularity of $A$. As in \eqref{eq:B-transpose},
$\Tr_d\bigl((G^{(A)}_{1,2}-M^{(A)}_{1,2})C\bigr)=\Tr_d\bigl(\cB_{1,2}[G^{(A)}_{1,2}-M^{(A)}_{1,2}]\,\widetilde C\bigr)$, so we can expand $\cB_{1,2}[G^{(A)}_{1,2}-M^{(A)}_{1,2}]$
as in the formula \eqref{eq:defect-two}, we get
\[
  \begin{aligned}
  \E\Tr_d\Bigl(\bigl(G^{(A)}_{1,2}-M^{(A)}_{1,2}\bigr)C\Bigr)
  ={}&\E\Tr_d\bigl(M_1A(G_2-M_2)\widetilde C\bigr)
     +\E\Tr_d\bigl(M_1\cS[G_1-M_1]G^{(A)}_{1,2}\widetilde C\bigr)\\
  &+\E\Tr_d\bigl(M_1\cS[G^{(A)}_{1,2}](G_2-M_2)\widetilde C\bigr)
     +\E\,\ntr\bigl(M_1\WR{R_1AR_2}\,\widetilde C\bigr).
  \end{aligned}
\]
Since $\|G_j-M_j\|\prec\frac1{N\eta}$ and $\|G^{(A)}_{1,2}\|\prec1+\frac1{N\eta^2}$, the first
three terms are $O_\prec\bigl(\frac1{N\eta}+\frac1{N^2\eta^3}\bigr)$.

For the last renormalized term, we expand the trace with respect to the entries of $W$ as before, and then do the integration by parts to each
$\E\bigl[(X_r)_{ij}\ntr(M_1\Delta_{r,ij}R_1AR_2\widetilde C)\bigr]$. As in the
proof of \cref{lem:fluct-moments}, the leading Gaussian term cancels the subtracted
terms exactly. The diagonal-variance term is $O_\prec(\frac1{N\eta})$, as in part (b). By \cref{prop:app-cumulants}, the higher cumulants
contribute $O_\prec(\frac1{N\eta^{3/2}})$. The real symmetric term is
\[
  \frac{2-\beta}{\beta}\,\frac1{N^2}\sum_r\E\Bigl[\Tr_{dN}\bigl(M_1K_rR_1^\Gamma K_rR_1AR_2\widetilde C\bigr)
  +\Tr_{dN}\bigl(M_1K_r(R_1AR_2)^\Gamma K_rR_2\widetilde C\bigr)\Bigr].
\]
By Cauchy--Schwarz for $\Tr_{dN}$ and $\|Z^\Gamma\|_\HS=\|Z\|_\HS$, each term inside the
expectation is at most
\[
  \frac CN\Bigl(\ntr(R_jR_j^*)\Bigr)^{1/2}\Bigl(\ntr\bigl(R_1AR_2(R_1AR_2)^*\bigr)\Bigr)^{1/2},
  \qquad j\in\{1,2\},
\]
and by \cref{lem:apriori}(i) and \cref{lem:regular-HS} this is stochastically dominated by
\[
  \frac1N\cdot\frac1{\eta^{1/2}}\cdot\frac1\eta\Bigl(1+\frac1{(N\eta^2)^{1/2}}\Bigr)
  =\frac1{N\eta^{3/2}}+\frac1{N^{3/2}\eta^{5/2}}.
\]
Converting the stochastic domination into expectations  and
absorbing $\frac1{N\eta}\le\frac1{N\eta^{3/2}}$ proves the proposition.
\end{proof}

At the scale
\begin{equation}\label{eq:eta-star}
  \eta_*:=N^{-3/5}
\end{equation}
we choose the fixed $\delta$ in \eqref{eq:domain} below $2/5$. The three error terms
are $N^{-1/5}$, $N^{-1/10}$ and $1$, so the right side of \cref{prop:regular-exp} is
$O(N^\xi)$. This is the smallest scale provided by the displayed bound; it is dictated
by the term $N^{-3/2}\eta^{-5/2}$.

\section{Weak QUE in a mesoscopic window}\label{sec:que}

\subsection{Overlap matrices}

Recall the lifted eigenvectors $v_\ell=Vu_\ell\in\C^d\otimes\C^N$ from \cref{lem:schur}(v),
and expand it as $v_\ell=\sum_kv_\ell(k)\otimes e_k$ with $v_\ell(k)\in\C^d$. Define the
overlap matrices
\[
  Q_{\ell\ell'}:=\sum_{k=1}^Nv_\ell(k)\,v_{\ell'}(k)^*\in M_d(\C),\qquad Q_\ell:=Q_{\ell\ell}.
\]
Then directly from the definition and \cref{lem:schur}, we have
\begin{equation}\label{eq:overlap-props}
  \Tr_d(BQ_{\ell\ell'})=\langle v_{\ell'},Bv_\ell\rangle,\qquad
  Q_{\ell'\ell}=Q_{\ell\ell'}^*,\qquad
  (Q_{\ell\ell'})_{11}=\Tr_d(JQ_{\ell\ell'})=\delta_{\ell\ell'},\qquad Q_\ell\ge0,
\end{equation}
and the spectral decomposition
\begin{equation}\label{eq:G-spectral}
  G(z)=\pt{R_\infty}+\frac1N\sum_{\ell=1}^N\frac{Q_\ell}{\lambda_\ell-z},\qquad
  G_{11}(z)=\frac1N\sum_{\ell=1}^N\frac1{\lambda_\ell-z}.
\end{equation}
The normalization $(Q_\ell)_{11}=1$ follows from the unit norm of $u_\ell$,
which is the first internal component of $v_\ell$.

QUE predicts that, for $\lambda_\ell$ near $E$, the matrix $Q_\ell$ is close to
$Q_E/q_E$ (the unique multiple of $Q_E$ with $(1,1)$ entry $1$), and that $Q_{\ell\ell'}$
is small for $\ell\neq\ell'$. Set
\[
  \eta_*=N^{-3/5},\qquad I_*:=\{\ell:\ |\lambda_\ell-E|\le\eta_*\},\qquad
  D_\ell:=Q_\ell-\frac{Q_E}{q_E},
\]
and measure the failure of QUE in this window by
\begin{equation}\label{eq:DN}
  \fD_N:=\sum_{\ell\in I_*}\|D_\ell\|_\HS^2+\sum_{\substack{\ell,\ell'\in I_*\\\ell\neq\ell'}}\|Q_{\ell\ell'}\|_\HS^2 .
\end{equation}
Note $(D_\ell)_{11}=0$.

\begin{lemma}[$\fD_N$ via regular observables]\label{lem:DN-regular}
For $a,b\in\{1,\dots,d\}$ the matrix $E_{ba}-\frac{(Q_E)_{ab}}{q_E}J$ is regular at $E$
(it is $(E_{ba})^\circ_E$), and
\[
  \Bigl\langle v_{\ell'},\Bigl(E_{ba}-\frac{(Q_E)_{ab}}{q_E}J\Bigr)v_\ell\Bigr\rangle
  =(Q_{\ell\ell'})_{ab}-\delta_{\ell\ell'}\frac{(Q_E)_{ab}}{q_E}.
\]
Consequently $\fD_N=\sum_{a,b=1}^d\sum_{\ell,\ell'\in I_*}
|\langle v_{\ell'},(E_{ba})^\circ_Ev_\ell\rangle|^2$, and
\[
  \sum_{\ell,\ell'\in I_*}|\langle v_{\ell'},B^\circ_Ev_\ell\rangle|^2\le d\,\|B\|^2\,\fD_N
  \qquad\text{for all }B\in M_d(\C).
\]
\end{lemma}

\begin{proof}
$\Tr_d\bigl(Q_E(E_{ba}-\frac{(Q_E)_{ab}}{q_E}J)\bigr)=(Q_E)_{ab}-(Q_E)_{ab}=0$, and the
formula follows from \eqref{eq:overlap-props}. For general $B$,
$\langle v_{\ell'},B^\circ_Ev_\ell\rangle=\Tr_d\bigl(B(Q_{\ell\ell'}-\delta_{\ell\ell'}Q_E/q_E)\bigr)$,
and Cauchy--Schwarz gives the bound with $\|B\|_\HS^2\le d\|B\|^2$.
\end{proof}

\subsection{The weak QUE estimate}

\begin{proposition}[Weak QUE]\label{prop:weak-que}
For every $\xi>0$ there is $C_\xi$ such that $\ \E\fD_N\le C_\xi N^{-1/5+\xi}$.
\end{proposition}

\begin{proof}
Fix $a,b$ with
$(E_{ba})^\circ_E\neq0$ and let $A:=(E_{ba})^\circ_E/\|(E_{ba})^\circ_E\|$. Both $A$ and
$A^*$ are regular at $E$ (as $Q_E$ is Hermitian). Let $z_*:=E+\ii\eta_*$ and consider
\[
\ntr\bigl(\Im R(z_*)\,A\,\Im R(z_*)\,A^*\bigr).
\]
On the one hand, using the spectral decomposition
$\Im R(z_*)=\sum_\ell\frac{\eta_*v_\ell v_\ell^*}{|\lambda_\ell-z_*|^2} $ , here  the background $R_\infty$ is zero because it is
self-adjoint, we have
\[
  \ntr\bigl(\Im R(z_*)\,A\,\Im R(z_*)\,A^*\bigr)=
  \frac{\eta_*^2}{N}\sum_{\ell,\ell'}\frac{|\langle v_\ell,Av_{\ell'}\rangle|^2}{|\lambda_\ell-z_*|^2|\lambda_{\ell'}-z_*|^2}\ge\ \frac1{4N\eta_*^2}\sum_{\ell,\ell'\in I_*}|\langle v_\ell,Av_{\ell'}\rangle|^2.
\]

On the other hand, we can expand $\ntr\bigl(\Im R(z_*)\,A\,\Im R(z_*)\,A^*\bigr)$ into the combination of the four quantities 
$\Tr_d\bigl(\pt{R(\zeta_1)AR(\zeta_2)}A^*\bigr)$ with
$\zeta_1,\zeta_2\in\{z_*,\bar z_*\}$. Then we can take the expectation and use the expectation of the two resolvent law \cref{prop:regular-exp} to control it. That is 

\begin{align}
    \E \ntr\bigl(\Im R(z_*)\,A\,\Im R(z_*)\,A^*\bigr)&\le C+C_\xi N^\xi\Bigl(\frac1{N^2\eta_*^3}+\frac1{N\eta_*^{3/2}}+\frac1{N^{3/2}\eta_*^{5/2}}\Bigr)\\
  &=C+C_\xi N^\xi\bigl(N^{-1/5}+N^{-1/10}+1\bigr)\\
  &\le C_\xi N^\xi .
\end{align}

Here we used that the deterministic parts are bounded due to the regularity of $A$.

 Combining these we get
$\E\sum_{\ell,\ell'\in I_*}|\langle v_\ell,Av_{\ell'}\rangle|^2\le4N\eta_*^2\,\E \ntr\bigl(\Im R(z_*)\,A\,\Im R(z_*)\,A^*\bigr)
\le C_\xi N^{-1/5+\xi}$. Summing over the $d^2$ pairs $(a,b)$ and using
\cref{lem:DN-regular} proves the claim.
\end{proof}

\begin{remark}\label{rem:que-use}
\begin{enumerate}
  \item By Markov's inequality, \cref{prop:weak-que} implies that with probability
  $1-O(N^{-1/10+\xi})$ we have
  $|\langle v_\ell,B^\circ_Ev_{\ell'}\rangle|\le CN^{-1/20}\|B\|$ simultaneously for all
  $\ell,\ell'\in I_*$. The loop equation argument uses the expectation bound on
  $\fD_N$, and all the other quantities are
  bounded by $N^{C\xi}$ on a high probability event, so the QUE errors enter the proof as
  $N^{C\xi}\E[\fD_N^{1/2}+\fD_N]$, and no cut-off needs to be inserted into an integration
  by parts.
  \item The diagonal part of $\fD_N$ (the $D_\ell$) controls the microscopic profile of
  $G$ (\cref{lem:profile}); the off-diagonal part (the $Q_{\ell\ell'}$, $\ell\ne\ell'$)
  controls the two correction terms in the loop equation (\cref{prop:corrections}).
\end{enumerate}
\end{remark}

We also need a crude global bound on all overlaps, used for eigenvalues outside $I_*$.

\begin{lemma}[Global overlap bounds]\label{lem:global-overlaps}
On the event $\max_r\|X_r\|\le C_0$,
\[
  \sup_\ell\sum_{\ell'}\|Q_{\ell\ell'}\|_\HS^2\le C,\qquad
  \sup_{\ell'}\sum_{\ell}\|Q_{\ell\ell'}\|_\HS^2\le C,\qquad \sup_\ell\|Q_\ell\|\le C .
\]
\end{lemma}

\begin{proof}
$(Q_{\ell\ell'})_{ab}=\langle v_{\ell'},E_{ba}v_\ell\rangle=\langle u_{\ell'},V^*E_{ba}Vu_\ell\rangle$.
Since $(u_{\ell'})$ is an orthonormal basis, Parseval gives
$\sum_{\ell'}|(Q_{\ell\ell'})_{ab}|^2=\|V^*E_{ba}Vu_\ell\|^2\le\|V\|^4\le C$. Sum over
$a,b$; the column bound follows from $Q_{\ell'\ell}=Q_{\ell\ell'}^*$, and
$\|Q_\ell\|\le\Tr_dQ_\ell=\|v_\ell\|^2\le\|V\|^2$.
\end{proof}

\section{Microscopic loop equations and bulk universality}\label{sec:loop}

In this section, we derive the microscopic bulk loop equations from the Schwinger--Dyson equation and the weak QUE estimate. Bulk universality then follows from the characterization of the $\mathrm{Sine}_\beta$ point process through the bulk loop equations. 

\subsection{Bulk loop equations}
Before stating the bulk loop equations, we introduce some notation. Set
\[
  A_E:=\Re M_+(E),\qquad Q_E:=\Im M_+(E),\qquad q_E:=(Q_E)_{11}=\pi\rho(E),\qquad
  C_E:=\cS[Q_E]Q_E .
\]
We rescale the eigenvalues around $E$ by setting $x_\ell:=Nq_E(\lambda_\ell-E)$. For $w\in\C\setminus\R$, we define $z(w):=E+w/(Nq_E)$ and the rescaled Stieltjes transform
\[
  s_N(w):=\frac{G_{11}(z(w))-(A_E)_{11}}{q_E}=\sum_{\ell=1}^N\frac1{x_\ell-w}-\frac{(A_E)_{11}}{q_E}.
\]
Throughout this section, we fix a compact set $\cK\subset\C\setminus\R$ and take $w,w_1,\dots,w_p\in\cK$. The main result of this section, stated below, shows that $s_N$ satisfies the bulk loop equations up to an error $O(N^{-1/10+\eps})$. Its proof is given in \Cref{sec:conclusion}.

\begin{proposition}[Microscopic bulk loop equations]\label{prop:loop}
Fix $p\ge1$, a compact $\cK\subset\C\setminus\R$ and $\eps>0$. Uniformly in
$w_1,\dots,w_p\in\cK$ (in any half planes),
\begin{equation}\label{eq:loop}
  \begin{aligned}
  &\E\Bigl[\Bigl(s_N(w_1)^2+1+\frac{2-\beta}{\beta}\,\partial_{w_1}s_N(w_1)\Bigr)\prod_{j=2}^ps_N(w_j)\Bigr]\\
  &\qquad+\frac2\beta\sum_{j=2}^p\E\Bigl[\partial_{w_j}\frac{s_N(w_1)-s_N(w_j)}{w_1-w_j}
  \prod_{\substack{i=2\\i\ne j}}^ps_N(w_i)\Bigr]
  =O\bigl(N^{-1/10+\eps}\bigr).
  \end{aligned}
\end{equation}
\end{proposition}

Bulk universality \cref{thm:main} then follows from the characterization of the $\mathrm{Sine}_\beta$ point process through the bulk loop equations. 

\begin{theorem}[Bourgade--Huang {\cite[Theorem~1.9]{BH}}]\label{thm:BH}
Let $\beta>0$ be rational, and let $s_N$ be random particle-generated Nevanlinna functions
with Schwarz reflection and all moments at nonreal points. Suppose that for every $p\ge1$
and every compact $\cK\subset\C\setminus\R$, the left side of \eqref{eq:loop} tends to $0$ uniformly in $w_1,\dots,w_p\in\cK$ (including mixed half
planes and repeated points). Then the associated point configurations converge in
distribution, for the vague topology, to $\mathrm{Sine}_\beta$ with intensity $1/\pi$.
\end{theorem}

The characterization \cite[Theorem~1.9]{BH} allows the error divided by
$1+\E[\max_j|s_N(w_j)|^{p+1}]$ to tend uniformly to zero, and also permits restrictions
to good events. Taking the good event to be the whole space, an absolute $o(1)$ error
meets this error hypothesis. Also The rationality
assumption on $\beta$ holds for both $\beta=1$ and $\beta=2$.

Combining \cref{sec:locallaws,sec:que} with the microscopic loop equations gives the
following proposition. We remark that it does not use noncompositeness \Cref{def:noncomposite}.

\begin{proposition}[Universality at a regular energy]\label{prop:regular}
Let $H_N$ be the polynomial of Wigner matrices as defined in \cref{def:model}, and suppose
a linearization of $p$
(\cref{sec:linearization}) satisfies (R) and (S) at the bulk energy $E$. Then
\eqref{eq:main-pp} holds at $E$.
\end{proposition}

\begin{proof}
To identify the limiting point process, note that $s_N$ is a
\emph{particle-generated Nevanlinna function}: with
$\mu_N:=\sum_\ell\delta_{x_\ell}$,
\[
  s_N(w)=b_N+\int_\R\Bigl(\frac1{x-w}-\frac x{1+x^2}\Bigr)\mu_N(dx),\qquad
  b_N:=-\frac{(A_E)_{11}}{q_E}+\sum_\ell\frac{x_\ell}{1+x_\ell^2}\in\R,
\]
it satisfies $s_N(\bar w)=\overline{s_N(w)}$, and $|s_N(w)|\le N/|\Im w|+C$, so it has
all moments for each fixed $N$.

Taking $0<\eps<1/10$ in \cref{prop:loop}, $s_N$ satisfies the hypotheses of
\cref{thm:BH}, with error $O(N^{-1/10+\eps})=o(1)$. 
We conclude that its point configuration $\mu_N=\sum_\ell\delta_{Nq_E(\lambda_\ell-E)}$ converges to $\mathrm{Sine}_\beta$ in distribution for the vague topology,
so \eqref{eq:main-pp} holds.
\end{proof}

\begin{proof}[Proof of \cref{thm:main}]
By \cref{prop:generic}, every bulk energy $E\notin\mathcal E_p$ satisfies (R) and (S) for
the fixed minimal linearization; apply \cref{prop:regular}. The set $\mathcal E_p$ depends
only on $p$ (through the linearization and the free semicircular MDE), not on $N$ or on
the distribution of the entries.
\end{proof}

\subsection{Finite-\texorpdfstring{$N$}{N} Schwinger--Dyson equation}
The starting point for deriving the bulk loop equation \eqref{eq:loop} is the finite-$N$ Schwinger--Dyson equation at the microscopic scale. To state it, we introduce some notation. Recall $\cS[\cdot]$ from \eqref{e:defS}, and define
\[
  F_z(X):=I_d-(K_0-zJ)X+\cS[X]X,\qquad X\in M_d(\C),
\]
so that $F_z(M(z))=0$ by \eqref{eq:mde}.

Fix $p\ge1$ and $w,w_1,\dots,w_p\in\cK$. We write $R_j:=R(z(w_j))$, $G_j:=G(z(w_j))$, and $s_j:=s_N(w_j)$, and set
\[
  \Pi_2^p:=\prod_{j=2}^ps_j,\qquad \Pi^{(j)}:=\prod_{\substack{i=2\\i\neq j}}^ps_i,
\]
with the convention that empty products are equal to $1$. We define the two correction terms
\begin{align}
  \cT(z)&:=\frac1{N^2}\sum_{r=1}^k\sum_{a,b=1}^N\Tr_d\bigl(K_rR^{ab}(z)K_rR^{ab}(z)\bigr)
  =\frac1{N^2}\sum_{r=1}^k\Tr_{dN}\bigl(K_rR(z)^\Gamma K_rR(z)\bigr),\label{eq:TN}\\
  \cP_{1j}&:=\frac1{N^3q_E}\sum_{r=1}^k\sum_{a,b=1}^N\Tr_d\bigl(K_rR_1^{ab}\bigr)\,
  \Tr_d\bigl(K_r(R_jJR_j)^{ba}\bigr),\qquad 2\le j\le p.\label{eq:PN}
\end{align}
In \eqref{eq:PN}, $R_jJR_j=\partial_zR(z)\big|_{z=z(w_j)}$ is the derivative of the linearized resolvent with respect to the spectral parameter.

\begin{proposition}[Schwinger--Dyson equation]\label{prop:SD}
For every $\eps>0$, uniformly in $w_1,\dots,w_p\in\cK$,
\begin{equation}\label{eq:sde}
  \E\Bigl[\Bigl(\Tr_dF_{z(w_1)}(G_1)+\frac{2-\beta}{\beta}\cT(z(w_1))\Bigr)\Pi_2^p\Bigr]
  +\frac2\beta\sum_{j=2}^p\E\bigl[\cP_{1j}\,\Pi^{(j)}\bigr]=O(N^{-1/2+\eps}).
\end{equation}
\end{proposition}

The proof of \Cref{prop:SD}, which relies on the resolvent identity and a cumulant expansion, is postponed to \Cref{sec:conclusion}. To derive \eqref{eq:loop} from \eqref{eq:sde}, we show in \Cref{lem:quadratic} that
\[
  \Tr_dF_{z(w)}\bigl(G(z(w))\bigr)\approx\bigl(s_N(w)^2+1\bigr)\Tr_dC_E,
\]
and in \Cref{prop:corrections} that
\[
  \cT(z(w))\approx\partial_ws_N(w)\Tr_dC_E,\qquad
  \cP_{1j}\approx\partial_{w_j}\frac{s_N(w_1)-s_N(w_j)}{w_1-w_j}\Tr_dC_E.
\]
Since these approximations hold with sufficiently small errors, and Condition~(S) ensures that $\Tr_dC_E>0$, substituting them into \eqref{eq:sde} and dividing by $\Tr_dC_E$ yields the bulk loop equation \eqref{eq:loop}.

\subsection{Microscopic coordinates and a priori bounds}
In this subsection, we derive some priori bounds on the Stieltjes transform and resolvent.
 Taking imaginary parts of $s_N(w)$ gives the microscopic Ward identity
\begin{equation}\label{eq:micro-ward}
  \sum_\ell\frac1{|\lambda_\ell-z(w)|^2}=\frac{N^2q_E^2\Im s_N(w)}{\Im w}\le CN^2|s_N(w)|,
  \qquad\frac1{|\lambda_\ell-z(w)|}\le CN .
\end{equation}

\begin{lemma}[A priori bounds at the microscopic scale]\label{lem:micro-apriori}
Fix $\xi\in(0,\frac1{10})$ and $t_0>0$ small. There is an event $\Omega_\xi$ with
$\PP(\Omega_\xi^c)\le C_{\xi,D}N^{-D}$ for all $D$, on which, uniformly in $w\in\cK$:
\begin{enumerate}[label=(\roman*)]
  \item $\max_{i,j}\|R^{ij}(z(w))\|+\|G(z(w))\|+|s_N(w)|\le CN^\xi$;
  \item $\#\{\ell:|\lambda_\ell-E|\le t\}\le CNt$ for $N^{-1+\xi}\le t\le t_0$;
  \item $\sum_{\ell:|\lambda_\ell-E|>t}|\lambda_\ell-E|^{-h}\le C_hNt^{1-h}$ for $h\ge2$ and
  $N^{-1+\xi}\le t\le t_0$;
  \item $\sum_\ell|\lambda_\ell-z(w)|^{-1}\le CN^{1+\xi}$;
  \item $\max_r\|X_r\|\le C_0$ and $\max_{r,i,j}|(X_r)_{ij}|\le N^{-1/2+\xi}$.
\end{enumerate}
Moreover, all the quantities above have moments bounded polynomially in $N$ on the
whole probability space. The same is true of fixed products of resolvent entries,
normalized traces, and their matrix-entry derivatives of any fixed order.
\end{lemma}

\begin{proof}
Let $\Omega_\xi$ be the event where (v) holds and where the bounds of
\cref{thm:one-law} hold with loss $N^{\xi/4}$ for all $|\Re z-E|\le2t_0$ and
$N^{-1+\xi}\le|\Im z|\le1$ (a grid argument as in \cref{thm:two-law}). It has
overwhelming probability.

(i) It suffices to take $\Im w>0$; write $z(w)=x+\ii y$, so $y\asymp N^{-1}$. Fix
$\eta_0':=N^{-1+\xi}$. For a coordinate vector $e_\alpha$ of $\C^{dN}$, by
\cref{lem:schur}(v) the function
\[
  y'\mapsto y'\,(\Im R(x+\ii y'))_{\alpha\alpha}
  =\sum_\ell\frac{y'^2|\langle e_\alpha,v_\ell\rangle|^2}{(\lambda_\ell-x)^2+y'^2}
\]
is nondecreasing, so
$(\Im R(x+\ii y'))_{\alpha\alpha}\le\frac{\eta_0'}{y'}(\Im R(x+\ii\eta_0'))_{\alpha\alpha}
\le\frac{C\eta_0'}{y'}$ for $y'\le\eta_0'$. By $\partial_{y'}R=\ii RJR$ and the Ward identity
of \cref{lem:schur}(iii),
\[
  \bigl|\partial_{y'}R_{\alpha\gamma}(x+\ii y')\bigr|
  \le\|JR^*e_\alpha\|\,\|JRe_\gamma\|
  =\frac{\bigl((\Im R)_{\alpha\alpha}(\Im R)_{\gamma\gamma}\bigr)^{1/2}}{y'}\le\frac{C\eta_0'}{y'^2}.
\]
Integrating from $y$ to $\eta_0'$ gives $|R_{\alpha\gamma}(x+\ii y)|\le C+C\eta_0'/y\le CN^\xi$.
The bounds on $G$ and $s_N$ follow by averaging.

(ii) Each $\ell$ with $|\lambda_\ell-E|\le t$ contributes at least $\frac1{2t}$ to
$\Im\Tr_N(H_N-E-\ii t)^{-1}=N\Im G_{11}(E+\ii t)\le CN$. (iii) Dyadic decomposition and (ii);
the $\ell$ with $|\lambda_\ell-E|>t_0$ contribute at most $CN$. (iv) The at most $CN^\xi$
eigenvalues within $N^{-1+\xi}$ of $E$ contribute $\le CN$ each by \eqref{eq:micro-ward};
the dyadic shells beyond contribute $O(N\log N)$.

For the moment bounds: $\|(H_N-z)^{-1}\|\le|\Im z|^{-1}$, and $R_\infty$, $V$ are
polynomials in $X$, so all fixed products and derivatives have polynomially bounded
moments.
\end{proof}

\subsection{Microscopic profile of \texorpdfstring{$G$}{G}}

We quantify the approximation of $G(z(w))$ by $A_E+s_N(w)Q_E$ at the microscopic
scale. Define
\[
  \Xi_N(w):=G(z(w))-A_E-s_N(w)\,Q_E,\qquad
  \widetilde A_E:=A_E-\frac{(A_E)_{11}}{q_E}Q_E,
\]
so that $(\Xi_N(w))_{11}=0$.

\begin{lemma}\label{lem:profile}
We recall $\fD_N$ from \eqref{eq:DN} and  $\Omega_\xi$  from \Cref{lem:micro-apriori}. On $\Omega_\xi$, uniformly in $w\in\cK$,
\[
  \|\Xi_N(w)\|\le C\fD_N^{1/2}\bigl(1+|s_N(w)|^{1/2}\bigr)+CN^{-1/10}
  \le CN^{\xi/2}\fD_N^{1/2}+CN^{-1/10}.
\]
\end{lemma}

\begin{lemma}[Quadratic reduction]\label{lem:quadratic}
For all $s\in\C$, $\ F_E(A_E+sQ_E)=(s^2+1)\,C_E$. On $\Omega_\xi$, uniformly in $w\in\cK$,
\[
  \Bigl|\Tr_dF_{z(w)}\bigl(G(z(w))\bigr)-\bigl(s_N(w)^2+1\bigr)\Tr_dC_E\Bigr|
  \le CN^{2\xi}\bigl(\fD_N^{1/2}+N^{-1/10}\bigr).
\]
\end{lemma}

\begin{proof}[Proof of \Cref{lem:profile}]
For $\zeta\in\C\setminus\R$ let
\[
  \Phi(\zeta):=\frac1N\sum_\ell\frac{D_\ell}{\lambda_\ell-\zeta}=\Phi^{\rm n}(\zeta)+\Phi^{\rm f}(\zeta),
\]
where $\Phi^{\rm n}$ and $\Phi^{\rm f}$ contain the terms with $\ell\in I_*$ and
$\ell\notin I_*$. By \eqref{eq:G-spectral},
\begin{equation}\label{eq:Xi-spectral}
  \Xi_N(w)=\Phi(z(w))+\pt{R_\infty}-\widetilde A_E .
\end{equation}
The background term $\pt{R_\infty}$ is independent of $w$. Let
$\eta':=N^{-7/10}$ and $z':=E+\ii\eta'$, so $N^{-1}\ll\eta'\ll\eta_*$. Then
\[
  \Xi_N(w)=\Phi^{\rm n}(z(w))+\bigl(\Phi^{\rm f}(z(w))-\Phi^{\rm f}(z')\bigr)-\Phi^{\rm n}(z')
  +\bigl(\Phi(z')+\pt{R_\infty}-\widetilde A_E\bigr),
\]
and we estimate the four terms separately.
\begin{itemize}
  \item By Cauchy--Schwarz, \eqref{eq:DN} and \eqref{eq:micro-ward},
  $\|\Phi^{\rm n}(z(w))\|\le\frac1N\fD_N^{1/2}\bigl(\sum_\ell|\lambda_\ell-z(w)|^{-2}\bigr)^{1/2}
  \le C\fD_N^{1/2}|s_N(w)|^{1/2}$.
  \item Since $|I_*|\le CN\eta_*$ and $|\lambda_\ell-z'|\ge\eta'$,
  $\|\Phi^{\rm n}(z')\|\le\frac1N\fD_N^{1/2}\frac{|I_*|^{1/2}}{\eta'}
  \le C\fD_N^{1/2}\frac{(N\eta_*)^{1/2}}{N\eta'}=C\fD_N^{1/2}N^{-1/10}$.
  \item For $\ell\notin I_*$, both $|\lambda_\ell-z(w)|$ and $|\lambda_\ell-z'|$ are at
  least $\frac12|\lambda_\ell-E|$, and $|z(w)-z'|\le C\eta'$. With $\|D_\ell\|\le C$
  (\cref{lem:global-overlaps}) and \cref{lem:micro-apriori}(iii),
  $\|\Phi^{\rm f}(z(w))-\Phi^{\rm f}(z')\|\le\frac{C\eta'}N\sum_{\ell\notin I_*}|\lambda_\ell-E|^{-2}
  \le C\frac{\eta'}{\eta_*}=CN^{-1/10}$.
  \item By \eqref{eq:G-spectral} and $(\pt{R_\infty})_{11}=0$,
  $\Phi(z')+\pt{R_\infty}=G(z')-\frac{Q_E}{q_E}G_{11}(z')$, while
  $M_+(E)-\frac{Q_E}{q_E}(M_+(E))_{11}=\widetilde A_E$. Hence by the local law and
  \cref{lem:boundary}(i),
  $\|\Phi(z')+\pt{R_\infty}-\widetilde A_E\|\le C\|G(z')-M_+(E)\|
  \le C\bigl(\frac{N^{\xi/4}}{N\eta'}+\eta'\bigr)\le CN^{-1/10}$.
\end{itemize}
The second inequality of the lemma uses $|s_N|\le CN^\xi$.
\end{proof}

\begin{proof}[Proof of \Cref{lem:quadratic}]
$s\mapsto F_E(A_E+sQ_E)$ is a matrix-valued quadratic polynomial with leading coefficient
$\cS[Q_E]Q_E=C_E$, and it has the roots $s=\pm\ii$ because $F_E(M_\pm(E))=0$. This gives us the
identity $\ F_E(A_E+sQ_E)=(s^2+1)\,C_E$. 

Now we restrict ourselves to the event $\Omega_\xi$ and prove that this identity still approximately
holds for $G(z(w))=A_E+sQ_E+\Xi_N(w)$ and $s_N(w)$. Let $G=G(z(w))$, $s=s_N(w)$. Since $F_z(Y)=F_E(Y)+(z-E)JY$ and $F_E$ is quadratic, we have
\[
  \begin{aligned}
  F_{z(w)}(G)-(s^2+1)C_E={}&(z(w)-E)JG-(K_0-EJ)\Xi_N(w)+\cS[A_E+sQ_E]\,\Xi_N(w)\\
  &+\cS[\Xi_N(w)](A_E+sQ_E)+\cS[\Xi_N(w)]\,\Xi_N(w) .
  \end{aligned}
\]
On $\Omega_\xi$, we have $|z(w)-E|\le C/N$ and $\|G\|+|s|+\|\Xi_N\|\le CN^\xi$, so the norm of the
right side is at most $CN^{\xi-1}+CN^\xi\|\Xi_N\|$. Then taking the trace and applying
\cref{lem:profile} we get the bound.
\end{proof}

\subsection{Identification of the correction terms}

We now show that, up to the QUE errors, we have $\cT(z(w))\approx\Tr_dC_E\cdot\partial_ws_N(w)$ and
$\cP_{1j}\approx\Tr_dC_E\cdot\Upsilon_{1j}$, where
\[
  \Upsilon_{1j}:=\partial_{w_j}\frac{s_N(w_1)-s_N(w_j)}{w_1-w_j}
  =\sum_\ell\frac1{(x_\ell-w_1)(x_\ell-w_j)^2},
\]
and it's interpreted as $\frac12s_N''(w_1)$ when $w_1=w_j$. As the first step, we expresses both terms
through overlap matrices $Q_{ll'}$.

\begin{lemma}\label{lem:spectral-corrections}
On the event $\max_r\|X_r\|\le C_0$, with $z_1=z(w_1)$ and $z_j=z(w_j)$, we have
\begin{align}
\begin{split}\label{e:TPeq}\cT(z_1)&=\frac1{N^2}\sum_{\ell,\ell'}\frac{\Tr_d(\cS[Q_{\ell\ell'}]Q_{\ell\ell'})}{(\lambda_\ell-z_1)(\lambda_{\ell'}-z_1)}
  +O\Bigl(\frac1N+\frac1{N^2}\sum_\ell\frac1{|\lambda_\ell-z_1|}\Bigr)\qquad(\beta=1),\\
  \cP_{1j}&=\frac1{N^3q_E}\sum_{\ell,\ell'}\frac{\Tr_d(\cS[Q_{\ell\ell'}]Q_{\ell'\ell})}{(\lambda_\ell-z_1)(\lambda_{\ell'}-z_j)^2}
  +O\Bigl(\frac1{N^3}\sum_\ell\frac1{|\lambda_\ell-z_j|^2}\Bigr).
\end{split}\end{align}
On $\Omega_\xi$ both the two error terms above are $O(N^{-1+\xi})$.
\end{lemma}

\begin{proposition}[Correction terms]\label{prop:corrections}
On $\Omega_\xi$, uniformly in $w_1,w_j\in\cK$ (where the two $w_i$ can be in the same or different half planes), we have
\begin{align*}
  \bigl|\cT(z(w_1))-\Tr_dC_E\cdot\partial_{w_1}s_N(w_1)\bigr|&\le C\bigl(N^{\xi/2}\fD_N^{1/2}+\fD_N+N^{-2/5+\xi}\bigr)\qquad(\beta=1),\\
  \bigl|\cP_{1j}-\Tr_dC_E\cdot\Upsilon_{1j}\bigr|&\le C\bigl(N^{\xi/2}\fD_N^{1/2}+\fD_N+N^{-2/5+\xi}\bigr).
\end{align*}
\end{proposition}

\begin{proof}[Proof of \Cref{lem:spectral-corrections}]
Recall that $R(z)=R_\infty+\sum_\ell\frac{v_\ell v_\ell^*}{\lambda_\ell-z}$ and
$R(z)JR(z)=\sum_\ell\frac{v_\ell v_\ell^*}{(\lambda_\ell-z)^2}$. Here we used $R_\infty J=0$. Now insert them into the
$\cT$ and $\cP_{1j}$. For the main terms one checks by expanding indices that
\begin{align*}
  \sum_{i,k}\Tr_d\bigl(K_r(v_\ell v_\ell^*)^{ki}\bigr)\Tr_d\bigl(K_r(v_{\ell'}v_{\ell'}^*)^{ik}\bigr)
  &=\Tr_d(K_rQ_{\ell\ell'}K_rQ_{\ell'\ell}),\\
  \sum_{i,k}\Tr_d\bigl(K_r(v_\ell v_\ell^T)^{ki}K_r(v_{\ell'}v_{\ell'}^T)^{ki}\bigr)
  &=\Tr_d(K_rQ_{\ell\ell'}K_rQ_{\ell\ell'}),
\end{align*}
where the second formula is for real $v_\ell$, as we are using a real eigenbasis when $\beta=1$. For the
first formula, $\Tr_d(K_r(v_\ell v_\ell^*)^{ki})=v_\ell(i)^*K_rv_\ell(k)$, so the left side is
\[
  \sum_{i,k}\bigl(v_\ell(i)^*K_rv_\ell(k)\bigr)\bigl(v_{\ell'}(k)^*K_rv_{\ell'}(i)\bigr)
  =\Tr_d\Bigl(K_r\sum_kv_\ell(k)v_{\ell'}(k)^*\,K_r\sum_iv_{\ell'}(i)v_\ell(i)^*\Bigr).
\]
The second one is similar. Then summing over $r$ produces $\cS$.

Now we deal with the background terms $R_\infty$. Since the internal dimension $d$ is fixed, we have
$\|R_\infty^\Gamma\|\le d\|R_\infty\|\le C$. In $\cT$, the term with two factors
$R_\infty$ is therefore $O(N^{-1})$. A term
with one $R_\infty$ and one $v_\ell v_\ell^*$ is $\frac1{N^2}\cdot\frac{O(\|v_\ell\|^2)}{|\lambda_\ell-z_1|}$.
In $\cP_{1j}$ the background enters only through $R_1$, and the $N\times N$ matrix
$\bigl(\Tr_d(K_rR_\infty^{ki})\bigr)_{k,i}$ has bounded operator norm, while
$\bigl(\Tr_d(K_r(v_\ell v_\ell^*)^{ik})\bigr)_{i,k}$ has trace norm not larger than $ C\|v_\ell\|^2$.
The last claim follows from \cref{lem:micro-apriori}(iv) and \eqref{eq:micro-ward}.
\end{proof}

\begin{proof}[Proof of \Cref{prop:corrections}]
\emph{Main terms.} Replacing $Q_\ell$ by $Q_E/q_E$ in the diagonal terms $\ell=\ell'$, and
using $\Tr_d(\cS[Q_E]Q_E)=\Tr_dC_E$ and $\lambda_\ell-z(w)=(x_\ell-w)/(Nq_E)$, we get
\[
  \frac{\Tr_dC_E}{N^2q_E^2}\sum_\ell\frac1{(\lambda_\ell-z_1)^2}=\Tr_dC_E\cdot\partial_{w_1}s_N(w_1),\qquad
  \frac{\Tr_dC_E}{N^3q_E^3}\sum_\ell\frac1{(\lambda_\ell-z_1)(\lambda_\ell-z_j)^2}=\Tr_dC_E\cdot\Upsilon_{1j}.
\]
We bound the difference between the spectral forms of \cref{lem:spectral-corrections}
and these main terms. By \cref{lem:global-overlaps}, we have
$|\Tr_d(\cS[Q_\ell]Q_\ell)-\Tr_dC_E/q_E^2|\le C\|D_\ell\|_\HS$ and
$|\Tr_d(\cS[Q_{\ell\ell'}]Q_{\ell\ell'})|+|\Tr_d(\cS[Q_{\ell\ell'}]Q_{\ell'\ell})|\le C\|Q_{\ell\ell'}\|_\HS^2$.
 Denote $z=z_1$. Now we first deal with the $\cT$ as follows.
\begin{itemize}
  \item \emph{Off-diagonal, both in the window.} Using $|\lambda_\ell-z|^{-1}\le CN$, we have
  $\frac1{N^2}\sum_{\ell\ne\ell'\in I_*}\frac{C\|Q_{\ell\ell'}\|_\HS^2}{|\lambda_\ell-z||\lambda_{\ell'}-z|}
  \le C\fD_N$.
  \item \emph{Diagonal, in the window.} By Cauchy--Schwarz and \eqref{eq:micro-ward}
  with $|\lambda_\ell-z|^{-4}\le CN^2|\lambda_\ell-z|^{-2}$, we have
  $\frac C{N^2}\sum_{\ell\in I_*}\frac{\|D_\ell\|_\HS}{|\lambda_\ell-z|^2}
  \le\frac{C}{N^2}\fD_N^{1/2}\bigl(\sum_\ell|\lambda_\ell-z|^{-4}\bigr)^{1/2}\le C\fD_N^{1/2}|s_N(w_1)|^{1/2}$.
  \item \emph{At least one index outside the window.} If $\ell'\notin I_*$ then
  $|\lambda_{\ell'}-z|\ge\eta_*/2$, and the row bound of \cref{lem:global-overlaps} gives
  $\frac{C}{N^2\eta_*}\sum_\ell|\lambda_\ell-z|^{-1}\le CN^{-2/5+\xi}$ by
  \cref{lem:micro-apriori}(iv). The case $\ell\notin I_*$ uses the column bound.
  \item \emph{Main term outside the window.} Extending the main term from $I_*$ to all
  $\ell$ costs $\frac C{N^2}\sum_{\ell\notin I_*}|\lambda_\ell-z|^{-2}\le\frac C{N\eta_*}=CN^{-2/5}$.
\end{itemize}
The background errors of \cref{lem:spectral-corrections} are $O(N^{-1+\xi})$. Then
using $|s_N|\le CN^\xi$ we get the bound for $\cT$.

Similarly we can deal with the analogous bounds for $\cP_{1j}$. For the off-diagonal terms in the
window  is bounded by  $C\fD_N$, and the diagonal terms in the window is bounded by
\[
  \frac{C}{N^3}\fD_N^{1/2}\Bigl(\sum_\ell\frac1{|\lambda_\ell-z_1|^{2}|\lambda_\ell-z_j|^{4}}\Bigr)^{1/2}
  \le C\fD_N^{1/2}|s_N(w_1)|^{1/2},
\]

 for
$\ell\notin I_*$ the bound is $\frac{C}{N^3\eta_*}\sum_{\ell'}|\lambda_{\ell'}-z_j|^{-2}\le CN^{-2/5}|s_N(w_j)|$, and  $\frac{C}{N^3\eta_*^2}\sum_\ell|\lambda_\ell-z_1|^{-1}\le CN^{-4/5+\xi}$ for
$\ell'\notin I_*$; and $\frac C{N^3}\sum_{\ell\notin I_*}|\lambda_\ell-E|^{-3}\le CN^{-4/5}$
for the main term outside the window. All are within the stated bound.
\end{proof}

\subsection{Proof of the Schwinger-Dyson equation and bulk loop equation}\label{sec:conclusion}
In this section, we derive the Schwinger--Dyson equation at the microscopic scale (\Cref{prop:SD}). We then combine it with \Cref{lem:quadratic,prop:corrections} to derive the bulk loop equation (\Cref{prop:loop}).
\begin{proof}[Proof of \Cref{prop:SD}]
Denote $z_1=z(w_1)$. Taking $\frac1N\Tr_{dN}$ of
$\bigl((K_0-z_1J)\otimes I_N-W\bigr)R_1=I$ we get the identity
\begin{equation}\label{eq:SD-start}
  d-\Tr_d\bigl((K_0-z_1J)G_1\bigr)=-\ntr(WR_1)=-\sum_{r,i,k}(X_r)_{ik}\,\ntr(\Delta_{r,ik}R_1).
\end{equation}
Multiply by $\Pi_2^p$, then take expectations, and apply the cumulant expansion \eqref{eq:gaussian-ibp} to each
$\E[(X_r)_{ik}\ntr(\Delta_{r,ik}R_1)\Pi_2^p]$  \emph{without}
restricting to any event. Now we deal with the produced terms respectively.

\emph{Derivative on $R_1$.} By \eqref{eq:cov-main} and \eqref{eq:cov-transpose}, we have
\[
  \frac1N\sum_{r,i,k}\ntr(\Delta_{r,ik}R_1\Delta_{r,ki}R_1)=\Tr_d(\cS[G_1]G_1),\qquad
  \frac1N\sum_{r,i,k}\ntr(\Delta_{r,ik}R_1\Delta_{r,ik}R_1)=\cT(z_1).
\]
Together with the left side of \eqref{eq:SD-start} this produces
$\Tr_dF_{z_1}(G_1)+\frac{2-\beta}\beta\cT(z_1)$.

\emph{Derivative on $\Pi_2^p$.} Since $s_j=\frac1{q_E}\ntr(JR_j)-\frac{(A_E)_{11}}{q_E}$, we have
\[
  \partial_{r,ki}s_j=\frac1{q_E}\ntr(JR_j\Delta_{r,ki}R_j)=\frac1{Nq_E}\Tr_d\bigl(K_r(R_jJR_j)^{ik}\bigr),
\]
and by \eqref{eq:cov-bilinear}, $\ntr(\Delta_{r,ik}R_1)=\frac1N\Tr_d(K_rR_1^{ki})$. So the
$\frac1N\partial_{r,ki}$ terms give exactly $\cP_{1j}\Pi^{(j)}$. In the real case the
$\frac1N\partial_{r,ik}$ terms give the same with $(R_jJR_j)^{ki}$ in place of
$(R_jJR_j)^{ik}$; since $K_r$ is real symmetric and $R_jJR_j$ is complex symmetric,
$\Tr_d(K_r(R_jJR_j)^{ki})=\Tr_d(K_r(R_jJR_j)^{ik})$, and the two contributions coincide.
This gives the factor $1+\frac{2-\beta}\beta=\frac2\beta$.

\emph{Diagonal variances.} The last term of \eqref{eq:gaussian-ibp} involves only the
$N$ indices $i=k$, each with prefactor $O(N^{-1})$. On $\Omega_\xi$,
$\partial_{r,ii}\ntr(\Delta_{r,ii}R_1)=\frac1N\Tr_d(K_rR_1^{ii}K_rR_1^{ii})=O(N^{-1+2\xi})$, and
$\ntr(\Delta_{r,ii}R_1)\,\partial_{r,ii}s_j=O(N^{-1+\xi})\cdot O(N^{\xi})$, where we used
$\|(R_jJR_j)^{ii}\|\le CN^{1+\xi}$ by Ward identity as in the proof of
\cref{lem:micro-apriori}(i). So these terms are $O(N^{-1+C\xi})$ in total.

\emph{Higher cumulants.} On $\Omega_\xi$, a derivative of order $a$ of
$\ntr(\Delta_{r,ik}R_1)$ is $O_a(N^{-1+(a+1)\xi})$. A derivative of positive order $b$
of $s_j$ is $O_b(N^{b\xi})$, because cyclicity of the trace combines the two resolvents next
to $J$ into one block of $R_jJR_j$, bounded by $CN^{1+\xi}$, while the remaining
$b-1$ resolvent blocks are bounded by $CN^\xi$. The factor $1/N$ cancels the first
power of $N$. For the undifferentiated factors, $|s_j|\le CN^\xi$. Thus every
order-$q$ derivative of $\ntr(\Delta_{r,ik}R_1)\Pi_2^p$ is bounded by
$O_{q,p}(N^{-1+(q+p)\xi})$.

For the remainder, use the entry-independent localization and smooth cutoff from
the proof of \cref{lem:app-perturbation}, now with $t_N=N^{-1/2+\xi}$ and inner
threshold $N^{-1/2+\xi/2}$. Define the localized event by the input-norm and
microscopic resolvent-block bounds for the matrix with the singled-out entry set
to zero. The derivative estimates hold uniformly for every replacement $w$ with
$|w|\le2t_N$ on this event. Indeed, on the
$2d$ coordinates at the sites $i,k$, a change of the entry
by $O(N^{-1/2+\xi})$ has resolvent perturbation parameter bounded by
\[
  CN^{-1/2+\xi}\max_{a,b\in\{i,k\}}\|R_j^{ab}\|
  \le CN^{-1/2+2\xi}=o(1).
\]
The finite-rank resolvent formula used in \cref{lem:app-perturbation} therefore
preserves the $O(N^\xi)$ block bounds. The perturbed matrices are still Hermitian,
so the Ward identity preserves the $O(N^{1+\xi})$ bound on blocks of $R_jJR_j$.
The Schur representation also gives polynomial moment bounds, uniformly on this
replacement ball, on the whole probability space.

A cumulant of order $q+1$ is $O(N^{-(q+1)/2})$, and there are $O(N^2)$ entries.
Consequently, for $q\ge2$ their total contribution is
\[
  O_{q,p}\bigl(N^{(1-q)/2+(q+p)\xi}\bigr)
  =O_{q,p}\bigl(N^{-1/2+(p+2)\xi}\bigr),
\]
since $\xi<1/10$. After truncation at order $L$, the small-entry part of the summed
remainder is bounded by
\[
  C_{L,p}N^2N^{-(L+2)/2}N^{-1+(L+1+p)\xi}
  =C_{L,p}N^{-L/2+(L+1+p)\xi}.
\]
Here $N^{-(L+2)/2}$ is the entry-moment bound from the cumulant remainder formula.
Choose $L$ large to make this $O(N^{-D})$ for any prescribed $D$. For the cutoff
terms, their derivatives are supported outside the inner threshold and are bounded
by fixed powers of $t_N^{-1}$; higher entry moments make their contribution
$O(N^{-D})$, exactly as in \cref{lem:app-perturbation}. H\"older's inequality and the
polynomial moment bounds control the complement of the entry-independent localized
event. Finally choose $\xi$ sufficiently small that $(p+2)\xi<\eps$ and
$\xi<1/10$. This proves the proposition.
\end{proof}

\begin{proof}[Proof of \Cref{prop:loop}]
Substitute \cref{lem:quadratic} and \cref{prop:corrections} into \cref{prop:SD} and
divide by $\Tr_dC_E>0$. All three main terms come with the same factor $\Tr_dC_E$, which
is why dividing by it gives exactly the left side of \eqref{eq:loop}. It remains to bound
the errors in expectation.

On $\Omega_\xi$, each error is at most $CN^{2\xi}(\fD_N^{1/2}+\fD_N+N^{-1/10})$, and
$|\Pi_2^p|+|\Pi^{(j)}|\le CN^{(p-1)\xi}$. By Cauchy--Schwarz and \cref{prop:weak-que},
\[
  \E\bigl[\mathbf 1_{\Omega_\xi}N^{(p+1)\xi}(\fD_N^{1/2}+\fD_N+N^{-1/10})\bigr]
  \le CN^{(p+1)\xi}\bigl((\E\fD_N)^{1/2}+\E\fD_N+N^{-1/10}\bigr)\le C_\xi N^{-1/10+(p+2)\xi}.
\]
No independence between $\fD_N$ and the $s_j$ is needed. On $\Omega_\xi^c$ we use
H\"older, the polynomial moment bounds of \cref{lem:micro-apriori}, the deterministic
bound $|s_N(w)|\le N/|\Im w|+C$, and $\PP(\Omega_\xi^c)\le N^{-D}$. Choosing
$\xi=\min\{1/20,\eps/(2(p+2))\}$ proves \eqref{eq:loop}.
\end{proof}

\appendix
\section{Higher-order cumulants}\label{app:cumulants}

We estimate the higher-order cumulant terms appeared in the two-resolvent local law and its
expectation bound with regular observables. The estimates use the row, column, and
Hilbert--Schmidt bounds, which uses the Ward type inequality in \cref{lem:apriori}.

Set
\[
  \Psi:=\frac1{N\eta^2},\qquad
  \mathcal Y:=\Zq,\qquad
  P_{r,ij}:=\ntr\bigl(M_1\Delta_{r,ij}R_1AR_2C\bigr).
\]
Here $\mathcal Y$ is the fluctuation term of \cref{lem:fluct-moments}, $\Psi$ is its
target size, and $P_{r,ij}$ is the coefficient of $(X_r)_{ij}$ in its random part, so that
$\ntr(M_1WR_1AR_2C)=\sum_{r,i,j}(X_r)_{ij}P_{r,ij}$. We work on the event $\Omega$ in
\cref{lem:apriori}.

\subsection{Cumulant expansion and remainder}

For an off-diagonal entry $x=(X_r)_{ij}$, $i<j$, and a smooth function $F$ of the
entries, the cumulant expansion (e.g.\ \cite[Lemmas~3.1, 7.1]{HK}) is
\begin{equation}\label{eq:cumulant-expansion}
  \E[xF]=\sum_{n=1}^L\ \sum_{\mathbf s\in\{ij,ji\}^n}c(\mathbf s)\,
  \E\bigl[\partial_{r,s_1}\cdots\partial_{r,s_n}F\bigr]+\mathcal R_L,
  \qquad|c(\mathbf s)|\le C_nN^{-(n+1)/2},
\end{equation}
where the $c(\mathbf s)$ are normalized joint cumulants of $x,\bar x$ (in the real case the derivative is
$\partial_{r,ij}+\partial_{r,ji}$, which is covered by the formula), and $\mathcal R_L$ is the
Taylor remainder. The same holds for diagonal entries with $\mathbf s\in\{ii\}^n$. The
$n=1$ terms are \eqref{eq:gaussian-ibp}. 

\begin{lemma}[One-entry perturbations and the remainder]\label{lem:app-perturbation}
Fix $0<\epsilon<\frac14$ and set $t_N:=N^{-1/2+\epsilon}$. On $\Omega$, if
$|(X_r)_{ij}|\le t_N$, replacing this entry and its conjugate by any $w,\bar w$ with
$|w|\le2t_N$ changes every resolvent block by $O(t_N)$. For a diagonal entry, take
$w\in\R$. In particular, the bounds of \cref{lem:apriori} remain valid uniformly over
these replacements. Consequently, for
$F=P_{r,ij}\,\mathcal Y^{p-1}\overline{\mathcal Y}^p$ (or $F=P_{r,ij}$), the remainders
$\mathcal R_L$ summed over all entries are $O(N^{-D})$ if $L=L(p,D)$ is large.
\end{lemma}

\begin{proof}
Let $\mathbf 1_{ij}$ be the orthogonal projection onto the $2d$ internal coordinates at
the sites $i,j$ (onto $d$ coordinates if $i=j$). The change of $W$ is a matrix $B$ with
$B=\mathbf 1_{ij}B\mathbf 1_{ij}$ and $\|B\|\le Ct_N$. Let $R'$ be the new resolvent, the
Woodbury formula gives
\[
  R'=R+R\,\mathbf 1_{ij}B\bigl(I-\mathbf 1_{ij}R\,\mathbf 1_{ij}B\bigr)^{-1}\mathbf 1_{ij}R .
\]
On $\Omega$, we have $\|\mathbf 1_{ij}R\,\mathbf 1_{ij}\|\le C$, so the inverse is bounded and every
block of $R'-R$ is $O(t_N)$, uniformly for $|w|\le2t_N$. The norms $\|X_r\|$ stay bounded,
so \cref{lem:schur}(vi) and \cref{lem:apriori} apply to $R'$.

We give the localization needed to apply the remainder bound in
\cite[Lemmas~3.1, 7.1]{HK}. Fix the entry $x=(X_r)_{ij}$ and condition on all other
independent entries. Let $\Omega^{(r,ij)}_0$ be the event that the matrix with this entry
and its conjugate set to zero satisfies the bounds defining $\Omega$, with enlarged
fixed constants. This event is independent of $x$ and holds with overwhelming
probability by applying the preceding perturbation estimate on $\Omega\cap\{|x|\le t_N\}$.
On $\Omega^{(r,ij)}_0$, the same argument gives all a priori bounds uniformly for
$|w|\le2t_N$.

Write $F(w)$ for $F$ with the singled-out entry replaced by $w$. Choose a smooth cutoff
$\chi_N$ equal to $1$ for $|w|\le t_N$ and to $0$ for $|w|\ge2t_N$, with
$|\partial^a\chi_N|\le C_a t_N^{-|a|}$, and apply the conditional cumulant expansion to
$\chi_NF$. Here and below $\partial^a$ denotes real derivatives, or Wirtinger derivatives
in the complex case. By \cref{lem:app-derivatives}, uniformly on
$\Omega^{(r,ij)}_0$ and $|w|\le2t_N$,
\[
  |\partial^a F(w)|\le C_{a,p}N^{C_p},
\]
where $C_p$ is independent of the derivative order. Indeed,
$|\mathcal Y|\le C/\eta$ by \eqref{eq:Z-without-W}, and
\cref{lem:app-derivatives} gives $|\partial^a\mathcal Y|\le C_a/(N\eta^2)$ for $|a|\ge1$
and $|\partial^aP_{r,ij}|\le C_a/(N\eta)$ for $|a|\ge0$. Since $\eta\ge N^{-1}$, one may
take $C_p=2p$ after the product rule.

In the cited remainder estimate use the inner threshold
$s_N:=N^{-1/2+\epsilon/2}$. On $|w|\le s_N$ the cutoff is constant, so its derivatives do
not occur. The small-entry contribution is therefore at most
$C_{L,p}N^{C_p}\E|x|^{L+2}\le C_{L,p}N^{C_p-(L+2)/2}$.
The global derivative supremum of $\chi_NF$ is at most
$C_{L,p}N^{C_p}t_N^{-(L+1)}$ on $\Omega^{(r,ij)}_0$. For every fixed $m$ the moment
assumptions give
\[
  \E\bigl[|x|^{L+2}\mathbf1(|x|>s_N)\bigr]
  \le C_{L,m}N^{-(L+2)/2-m\epsilon/2}.
\]
Thus the large-entry contribution to the remainder is $O(N^{-D-2})$ by choosing $m$
large; the small-entry contribution has the same bound by choosing $L$ large.

For fixed $L$, the Schur representation in \cref{lem:schur} bounds all derivatives on
$|w|\le2t_N$ by a polynomial in $N$ and the norms of the other input matrices. Their
moments are polynomially bounded. H\"older's inequality therefore makes the contribution
of $(\Omega^{(r,ij)}_0)^c$ negligible to any prescribed power of $N$. The difference
between the expansions for $F$ and $\chi_NF$ is also negligible: it is supported on
$|x|>t_N$, and the same polynomial bounds and the moment assumptions control both $xF$
and every fixed derivative term there. Finally sum over the $O(N^2)$ entries. No
indicator depending on the differentiated entry is differentiated.
\end{proof}

\subsection{Chains and the summed Ward bound}

A \emph{chain} is a product
$\mathcal C=R_{j_1}B_1R_{j_2}\cdots B_{n-1}R_{j_n}$ with $1\le n\le3$, where each resolvent factor is one of $R_1,R_2,R_1^*,R_2^*$,
and $B_q\in M_d(\C)$ (possibly random, e.g.\ $\cS[G_1]$ or $\cS[G^{(A)}_{1,2}]$). Its
\emph{weight} is $w(\mathcal C):=\eta^{-(n-1)}\prod_q\|B_q\|$. Bounded matrices at the two
ends are absorbed into constants.

\begin{lemma}[Chain bounds]\label{lem:app-chains}
On $\Omega$, for every chain $\mathcal C$,
\[
  \max_{x,y}\|\mathcal C^{xy}\|\le C\,w(\mathcal C),\qquad
  \|\mathcal C\|_\HS\le C\sqrt{N/\eta}\;w(\mathcal C),\qquad
  \sum_{x,y}\|\mathcal C^{xy}\|\le CN^2(N\eta)^{-1/2}\,w(\mathcal C).
\]
\end{lemma}

\begin{proof}
The first bound is \cref{lem:apriori}. The second: keep the last resolvent in HS norm and
bound the others in operator norm. The third: $\sum_{x,y}\|\mathcal C^{xy}\|\le
N\|\mathcal C\|_\HS$ by Cauchy--Schwarz. Compared with $N^2$ times the first bound, this
gains a factor $(N\eta)^{-1/2}$.
\end{proof}

\subsection{Structure of the derivatives}

All directions are $\Delta_{r,xy}$ with $\{x,y\}=\{i,j\}$. Cyclicity of the trace and
$\Delta_{r,xy}=K_r\otimes E_{xy}$ give the cutting identity
\begin{equation}\label{eq:cutting}
  \ntr\bigl(Z_1\Delta_{r,xy}Z_2\bigr)=\frac1N\Tr_d\bigl(K_r(Z_2Z_1)^{yx}\bigr).
\end{equation}
Repeated use turns a normalized trace with $n$ insertions into a product of the form
\begin{equation}\label{eq:cyclic-word}
  \frac1N\Tr_d\bigl(K_r\,\mathcal C_1^{y_1x_2}\,K_r\,\mathcal C_2^{y_2x_3}\cdots K_r\,\mathcal C_n^{y_nx_1}\bigr),
\end{equation}
where $\mathcal C_q$ are chains and $\Delta_{r,x_qy_q}$ are the insertions.

\begin{lemma}[Derivatives]\label{lem:app-derivatives}
Fix $r$ and $i,j$. For $i\neq j$, take directions
$s_1,\dots,s_n\in\{ij,ji\}$; for $i=j$, take $s_1=\cdots=s_n=ii$. On $\Omega$:
\begin{enumerate}[label=(\roman*)]
  \item For $n\ge0$, $\partial_{r,s_1}\cdots\partial_{r,s_n}P_{r,ij}$ is a sum of at most
  $C_n$ terms of the form \eqref{eq:cyclic-word} with $n+1$ insertions and
  $\prod_qw(\mathcal C_q)\le C\eta^{-1}$. Hence $|\partial^nP_{r,ij}|\le C_n(N\eta)^{-1}=C_n\eta\Psi$.
  \item For $n\ge1$, $\partial_{r,s_1}\cdots\partial_{r,s_n}\mathcal Y$ is a sum of at most
  $C_n$ \emph{main terms} of the form \eqref{eq:cyclic-word} with $n$ insertions and
  $\prod_qw(\mathcal C_q)\le C\eta^{-2}$, plus error terms bounded by $C_n\Psi(N\eta)^{-1}$.
  Hence $|\partial^n\mathcal Y|\le C_n\Psi$.
\end{enumerate}
The same holds for $\overline{\mathcal Y}$.
\end{lemma}

\begin{proof}
Each derivative of a resolvent inserts one direction and one extra resolvent:
$\partial R=R\Delta R$.

(i) $P_{r,ij}$ is a trace with $1$ insertion and $2$ resolvents. After $n$ derivatives
there are $n+1$ insertions and $n+2$ resolvents, distributed over $n+1$ chains (each with
at least one resolvent), so the product of weights is $\eta^{-1}$.

(ii) Use \eqref{eq:Z-without-W}. If all derivatives hit resolvents of the outer trace,
a trace with $n_0$ resolvents and coefficient norms $\prod\|B\|$ becomes a term
\eqref{eq:cyclic-word} with $n$ insertions and total weight $\eta^{-n_0}\prod\|B\|$. For
$\ntr\bigl(M_1(K_0-z_1J-\cS[G_1])R_1AR_2C\bigr)$ this is $\eta^{-2}$; for
$\ntr\bigl(M_1\cS[G^{(A)}_{1,2}]R_2C\bigr)$ it is
$\eta^{-1}\cdot\|\cS[G^{(A)}_{1,2}]\|\le C\eta^{-2}$; for $\ntr(M_1AR_2C)$ it is $\eta^{-1}$.
If all derivatives hit the partial trace inside $\cS$, we move $\cS$ to the other factor,
$\ntr\bigl(M_1\cS[\pt{\partial^nZ'}]Z''\bigr)=\ntr\bigl(\partial^nZ'\,\cS[\pt{Z''M_1}]\bigr)$;
then $\partial^nZ'$ is the outer trace, and one checks the same weight $C\eta^{-2}$ (for
$Z'=R_1$ the coefficient is $\cS[\pt{R_1AR_2CM_1}]$, of norm $\le C\eta^{-1}$; for
$Z'=R_1AR_2$ it is $\cS[\pt{R_2CM_1}]$, of norm $\le C$). Each chain contains at most $3$
resolvents. If the derivatives are split between the outer trace and a partial trace
inside $\cS$, the differentiated partial trace satisfies, by \eqref{eq:cutting} and
\cref{lem:apriori},
\[
  \|\pt{\partial^bR_1}\|\le\frac{C_b}{N\eta},\qquad\|\pt{\partial^b(R_1AR_2)}\|\le\frac{C_b}{N\eta^2}\qquad(b\ge1),
\]
i.e.\ it is smaller by $(N\eta)^{-1}$ than the undifferentiated bound ($O(1)$ resp.\
$O(\eta^{-1})$). These are the error terms. The final bounds follow from
\cref{lem:app-chains}.
\end{proof}

\begin{lemma}[Parity]\label{lem:app-parity}
Let $i\ne j$. Consider a product of main terms coming from $\partial^{a_0}P_{r,ij}$ and from
$\partial^{a_q}\mathcal Y$ or $\partial^{a_q}\overline{\mathcal Y}$, $q=1,\dots,s$, with
$a_0+a_1+\dots+a_s=n$. The number of off-diagonal blocks ($\mathcal C^{xy}$ with $x\neq y$)
in this product has the parity of $n+1$. In particular, if $n=2$ there is at least one
off-diagonal block.
\end{lemma}

\begin{proof}
All indices are in $\{i,j\}$. Following the indices
around \eqref{eq:cyclic-word}, each insertion switches between $i$ and $j$, and each block
switches iff it is off-diagonal. Since we return to the start, the number of
off-diagonal blocks in one term has the parity of its number of insertions. The total
number of insertions is $(a_0+1)+a_1+\dots+a_s=n+1$.
\end{proof}

\subsection{The two estimates}

\begin{proposition}\label{prop:app-cumulants}
\begin{enumerate}[label=(\alph*)]
  \item In the expansion of $\E|\mathcal Y|^{2p}$ (\cref{lem:fluct-moments}), the terms
  with cumulants of order $\ge3$ are bounded by
  $C_p\sum_{s=0}^{2p-1}\Psi^{s+1}\E|\mathcal Y|^{2p-1-s}+O(N^{-D})$.
  \item In the expansion of $\E\,\ntr\bigl(M_1\WR{R_1AR_2}\,\widetilde C\bigr)$
  (\cref{prop:regular-exp}), the terms with cumulants of order $\ge3$ are
  $O_\prec\bigl(\frac1{N\eta^{3/2}}\bigr)$.
\end{enumerate}
\end{proposition}

\begin{proof}
(a) A term with a cumulant of order $n+1\ge3$ is bounded by a sum of terms
\[
  N^{-(n+1)/2}\sum_{r,i,j}\E\Bigl[|\partial^{a_0}P_{r,ij}|\prod_{q=1}^s|\partial^{a_q}\mathcal Y_q|\,
  |\mathcal Y|^{2p-1-s}\Bigr],
\]
where $a_0+a_1+\dots+a_s=n$, $a_0\ge0$, $a_q\ge1$ for $1\le q\le s$, and
$\mathcal Y_q\in\{\mathcal Y,\overline{\mathcal Y}\}$. By
\cref{lem:app-derivatives}, $|\partial^{a_0}P_{r,ij}|\le C\eta\Psi$ and
$|\partial^{a_q}\mathcal Y|\le C\Psi$.
\begin{itemize}
  \item If $n\ge3$: the coefficient is $N^{-(n+1)/2}N^2\eta\Psi^{s+1}\le\Psi^{s+1}$.
  \item If $n=2$ and $i=j$: only $N$ terms, coefficient $N^{-3/2}N\eta\Psi^{s+1}\le\Psi^{s+1}$.
  \item If $n=2$, $i\neq j$, error terms of \cref{lem:app-derivatives}(ii): these carry an
  extra factor $(N\eta)^{-1}$, so the coefficient is
  $N^{-3/2}N^2(N\eta)^{-1}\eta\Psi^{s+1}\le\Psi^{s+1}$.
  \item If $n=2$, $i\neq j$, main terms: the full chain matrices, before block selection,
  have coefficients independent of $i,j$. By \cref{lem:app-parity} there is an
  off-diagonal block; sum it over $(i,j)$ with \cref{lem:app-chains} and bound the other
  blocks individually. This gains $(N\eta)^{-1/2}$:
  $N^{-3/2}N^2(N\eta)^{-1/2}\eta\Psi^{s+1}=\eta^{1/2}\Psi^{s+1}$.
\end{itemize}
The remainder is $O(N^{-D})$ by \cref{lem:app-perturbation}.

(b) Now there are no powers, so $s=0$, $a_0=n$, and we use the bound
$|\partial^nP_{r,ij}|\le C(N\eta)^{-1}$ directly (with $\widetilde C$ in place of $C$). For
$n\ge3$: $N^{-(n+1)/2}N^2(N\eta)^{-1}\le(N\eta)^{-1}$. For $n=2$, parity and the summed
bound give $N^{-3/2}N^2(N\eta)^{-1/2}(N\eta)^{-1}=\frac1{N\eta^{3/2}}$; diagonal terms are
smaller. This proves (b).
\end{proof}

\begin{remark}
In (b) regularity of $A$, $C$ is not used; regularity enters \cref{prop:regular-exp} only
through the bounded stability inverse and through \cref{lem:regular-HS}.
\end{remark}

\bibliographystyle{plain}
\bibliography{references}

\end{document}